\documentclass[preprint,12pt]{elsarticle}
\usepackage{hyperref}
\hypersetup{
    pdfborder={0 0 2},
    linkbordercolor={0 1 0},
    citebordercolor={0 1 0}
}
\usepackage{fullpage}
\usepackage{amsmath,amsthm,amssymb,graphics}
\usepackage{epsfig}
\usepackage{mathrsfs}
\usepackage[percent]{overpic}
\usepackage{graphicx}
\usepackage{subcaption}
\usepackage{tikz}
\usepackage{booktabs}
\usepackage{multirow}
\usepackage{siunitx}
\usetikzlibrary{arrows.meta}
\usepackage{color}
\usepackage[margin=0.75in]{geometry}
\usepackage[figuresright]{rotating}
\usepackage{latexsym}
\usepackage{lscape}
\usepackage[rightcaption]{sidecap}
\graphicspath{ {images/} }

\usepackage{array}
\usepackage{enumitem}
\usepackage{float}
\usepackage{placeins}
\usepackage{graphicx}
\usepackage{comment}

\usepackage[percent]{overpic}
\usepackage[utf8]{inputenc}

\large\normalsize

\def\R{\mathbb{R}}
\def\d{\mathrm{d}}
\def\D{\mathrm{D}}

\def\ad{\mathrm{ad}}
\def\l{\mathrm{l}}
\def\m{\mathrm{m}}
\def\U{\mathcal{U}}
\def\UU{\mathcal{U}}
\def\T{\mathcal{T}}
\def\H{\mathcal{H}}
\def\Ho{H_{\mathrm{obs}}}

\def\x{\mathsf{x}}
\def\y{\mathsf{y}}
\def\u{\mathsf{u}}
\def\W{{W}_{\text{f}}}

\makeatletter
\def\ps@pprintTitle{%
  \let\@oddhead\@empty
  \let\@evenhead\@empty
  \let\@oddfoot\@empty
  \let\@evenfoot\@oddfoot
}
\makeatother

\begin{document}
\begin{frontmatter}

  \title{\textbf{Optimal control of chaotic systems with state constraints and target objectives: Application to the Lorenz–63 system}}

		\author[a]{Ihtisham Ul Haq}
		\ead{ihtisham.ul.haq.d2@math.nagoya-u.ac.jp}
		\author[a,b]{Serge Richard}
		\ead{richard@math.nagoya-u.ac.jp}
	\address[a]{ Graduate School of Mathematics, Nagoya University, Furo-cho, Chikusa-ku, Nagoya, 464-8602, Japan}
    \address[b]{ Institute for Liberal Arts and Sciences, Nagoya University, Furo-cho, Chikusa-ku, Nagoya, 464-8601, Japan}

\begin{abstract}
In this work, we apply optimal control (OPC) theory with state and control constraints to the Lorenz--63 system. 
Firstly, we develop an OPC framework to guide the system along a reference trajectory while minimizing the control effort. 
Secondly, we provide an OPC setting with state and control constraints to keep the system within a desired region. 
We consider two state-constraint functions that correspond to zero-triggered optimal control and early-triggered optimal control. 
The performance of these methods is examined for different perturbation limits and control-window lengths. 
We also compare the success rates and perturbation magnitudes of our methods with those of control simulation experiments 
and model predictive control. 
The results show that the early-triggered optimal control increases the success rate and reduces the required perturbation magnitude. 
\end{abstract}

\end{frontmatter}


\section{Introduction}\label{introduction_section}

Extreme weather events, such as heavy rains, floods, and typhoons, cause serious human, social, and economic losses \cite{Newman2023}. 
Therefore, accurate predictions are important, but predictions alone may not be enough to 
reduce the effects of extreme events \cite{Reichstein2025}, controlling them is another option. 
The atmosphere is nonlinear and chaotic, so small changes in its state can grow quickly and produce a very different future state. 
This sensitivity makes long-term prediction difficult, \
but simultaneously a small perturbation applied in the right direction and at the right time can change the future behavior 
of the system \cite{Miyoshi2022}. Early chaos-control studies focused mainly on stabilizing unstable motions. 
Ott et al.~used small parameter perturbations to stabilize unstable periodic orbits \cite{Ott1990}, 
while Pyragas introduced a continuous time-delayed feedback method \cite{Pyragas1992}. 
These and other basic approaches were reviewed in \cite{Boccaletti2000}. 
More recently, the focus has changed to using small interventions to reduce extreme events.

\begin{figure}[htbp]
    \centering
    \begin{overpic}[width=0.9\textwidth,height=0.40\textheight]
    {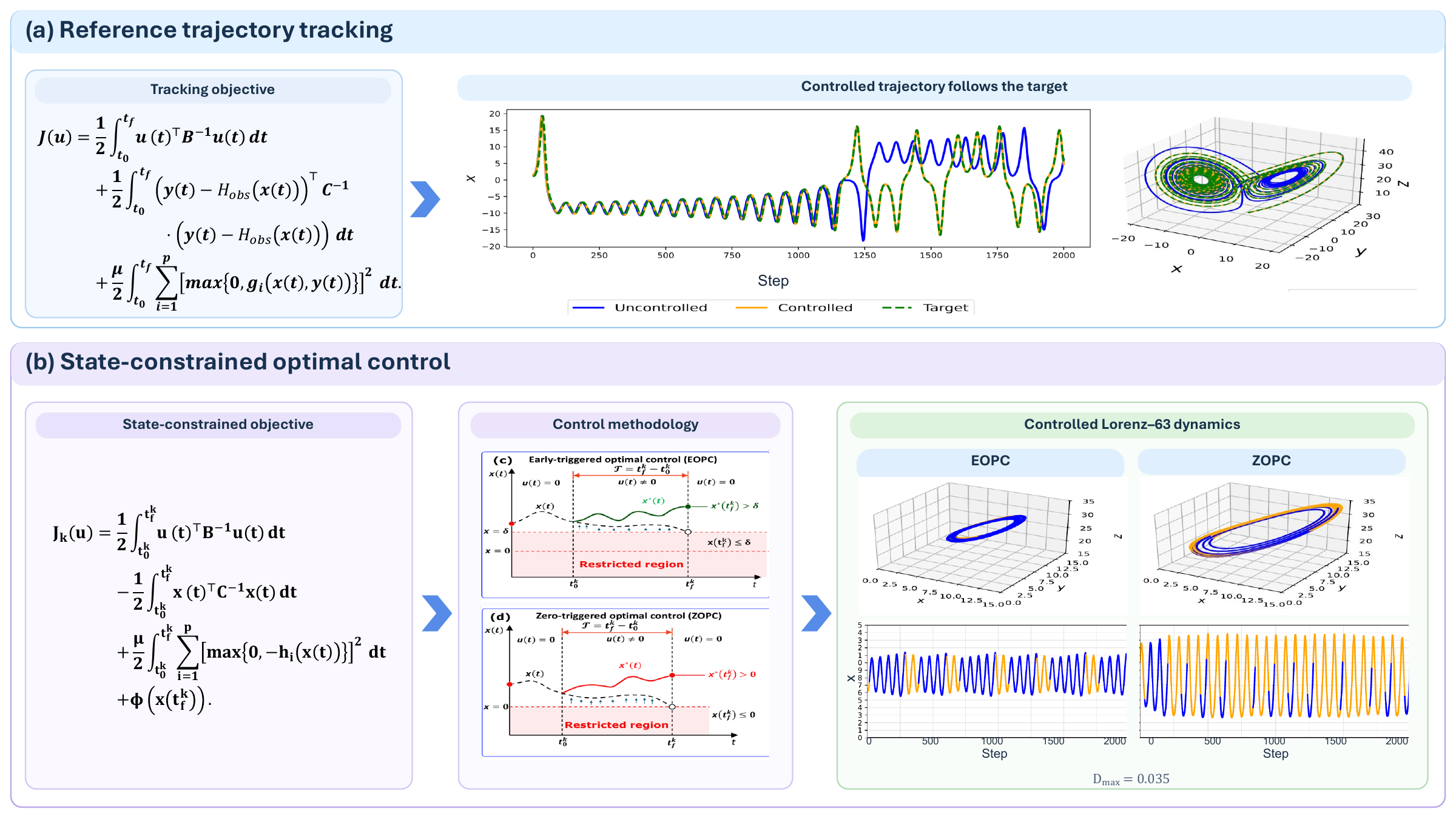}
    \end{overpic}
  \caption{Graphical abstract of the proposed optimal control framework for the chaotic system.}
    \label{abstract}
\end{figure}

Miyoshi and Sun introduced the control simulation experiments (CSE) 
and showed with the Lorenz-63 system that small perturbations can keep a trajectory 
on a desired wing of the butterfly attractor and prevent a regime shift \cite{Miyoshi2022}. 
Ouyang et al.~later used instability information to reduce the number and magnitude of perturbations required 
in the Lorenz-63 CSE \cite{Ouyang2023}. 
Sawada proposed the ensemble Kalman control (EnKC) method, in which the desired future state is treated 
as a pseudo-observation; an ensemble Kalman smoother is used to estimate a suitable perturbation magnitude \cite{Sawada2024}. 
Ohtsuka et al.~developed a convex optimization approach to determine the initial perturbation magnitudes 
for quantitative weather control \cite{Ohtsuka2025}, 
while Mitsui et al.~studied the reduction of extreme events in the Lorenz-96 system under limited intervention options \cite{Mitsui2025}. 
Kawasaki and Kotsuki \cite{Kawasaki2024} combined control theory with data assimilation for the Lorenz--63 system. 
Their method uses an ensemble Kalman filter to estimate the system state and applies control perturbations to prevent regime transitions.
Finally, Liu et al.~proposed an adaptive chaos-control method for controlling regime transitions in Lorenz models \cite{Liu2026}, 
and Kuroki et al.~combined the ensemble Kalman methods with model predictive control (MPC) to suppress localized extreme events 
in chaotic geophysical flows \cite{Kuroki2026}. 
Weather and climate modifications have also been studied as a dynamic optimization problem for atmospheric processes \cite{Soldatenko2021}. 

Let us emphasize that the performances of these approaches depend mainly on two factors: the forecast horizon and the control vector.
A long forecast horizon provides earlier information about a regime shift, but also increases forecast uncertainty and computational cost. 
In contrast, a short horizon provides more reliable forecasts but may not allow enough time for an effective intervention. 
About the control vector, in several CSE approaches this vector is scaled to have a defined Euclidean norm $\D$. 
If $\D$ is too small, the intervention may not be effective, 
while a large value may cause unnecessary state changes and requires unnecessary control effort. 
The direction of this vector is also important for satisfying the desired state constraints \cite{Nagai2025}. 
Therefore, effective control requires a framework that can determine the direction and magnitude of the control vector 
while minimizing unnecessary intervention and satisfying the state constraints. 
It should also be effective near regime transitions, so that a shorter forecast horizon and smaller control intervention are sufficient.

\begin{figure}[htbp]
    \centering
    \begin{overpic}[width=0.9\textwidth,height=0.40\textheight]
    {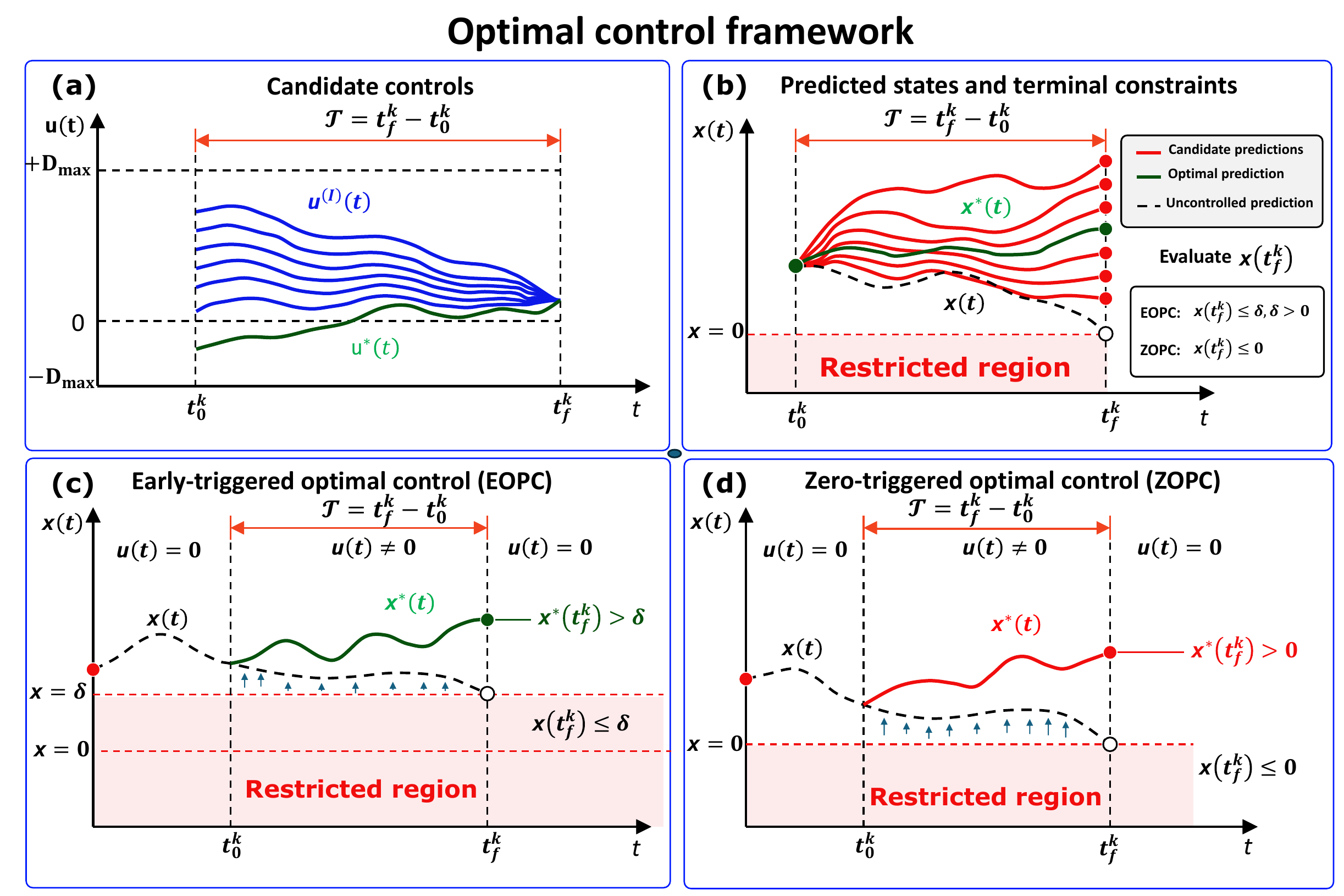}
    \end{overpic}
   \caption{Optimal control framework for EOPC and ZOPC.}
    \label{OPC_framework}
\end{figure}

Optimal control (OPC) theory provides a systematic way to determine the control input over a finite prediction horizon. 
The future state is forecast, and an optimization problem is solved that accounts for the control effort, state behavior,
and imposed constraints. 
Thus, we formulate in this work an OPC problem with state and control constraints. 
The controlled system is written as 
$$
\dot{\x}(t)=f\big(\x(t)\big)+A\u(t),
$$
where $f$ describes the uncontrolled dynamics of the system, 
$u$ the control input, and $A$ is a matrix. 
We also derive the state equation, adjoint equation, and optimal control conditions. 
At each time step, the method predicts the future state over a short control window and calculates the required control input. 
Then it updates the state and repeats the process. 
Figure~\ref{OPC_framework} provides an overview of the OPC framework. 
The mathematical formulation underlying each block of this framework, 
including the mechanisms of zero-triggered optimal control (ZOPC) and early-triggered optimal control (EOPC),
are developed in detail in Section~\ref{predictive_control}.

To test our approach, we apply it to the Lorenz--63 model. 
The Lorenz--63 model is a three-variable system originally developed as a simplified model of atmospheric convection. 
It is highly sensitive to its initial conditions and is given by
\begin{equation}\label{lorenz63}
\begin{aligned}
\frac{\d x}{\d t} &= \sigma(y-x), \quad
\frac{\d y}{\d t} = x(\rho-z)-y, \quad
\frac{\d z}{\d t} = xy-\beta z.
\end{aligned}
\end{equation}
Originally, $x$ represents the intensity of convective motion, while $y$ and $z$ represent 
the horizontal and vertical temperature differences, respectively \cite{Lorenz1963}. 
The parameters $\sigma$, $\rho$, and $\beta$ are positive constants, and we use the standard values 
$\sigma=10$, $\rho=28$, and $\beta=\frac{8}{3}$. 
These values produce chaotic behavior with the well-known butterfly attractor \cite{Sparrow1982}.

For this model our main goal is to keep the trajectory on a desired wing of the butterfly attractor and 
to prevent an undesirable regime shift. Clearly, this has to be achieved with a minimum control effort. 
We also want the control to be activated as infrequently as possible, and to use small magnitude of the perturbations. 
The success rates should also not decay when the forecast horizon is small. 
As a consequence, we examine how control-window length, perturbation magnitude, 
and state-constraint function affect control performance. 
These results provide a basis for extending the proposed approach to more complex atmospheric models.

The rest of this paper is organized as follows. 
In Section~\ref{problem 1} we formulate an OPC problem that guides an abstract chaotic system along a given reference trajectory 
with minimum control effort.
We develop in Section~\ref{predictive_control} an OPC problem for the Lorenz--63 system to keep the trajectory 
in the desired region and prevent undesirable regime shifts using minimum control perturbations. 
In Section~\ref{Comparison} we compare our results with those reported in previous studies. 
Finally, we summarizes the main findings of this work in Section~\ref{conclusion}.

\section{Optimal control for reference-trajectory tracking} \label{problem 1}

In this section, we consider an OPC problem in which  the system is guided to follow a reference or target trajectory 
while minimizing the required control effort. 
Four-dimensional variational (4D-Var) assimilation \cite{Asch2016} and OPC have a strong conceptual connection: 
both are formulated as constrained optimization problems over a finite time horizon. 
In 4D-Var, the initial state is adjusted so that the resulting model trajectory fits a sequence of observations. 
In OPC, the control input is optimized so that the system follows a desired trajectory while satisfying the state and control constraints. 
Motivated by the optimization structure of 4D-Var, we adapt its underlying idea to formulate our OPC problem. 
The standard 4D-Var cost function is
\begin{equation*}
\begin{aligned}
J(\x_0) ={}& \frac{1}{2}(\x_0-\x^{\mathrm{b}})^{\top} B_{\mathrm{b}}^{-1}(\x_0-\x^{\mathrm{b}})
+\frac{1}{2}\int_{t_0}^{t_f} \Big(\big(\y(t)-\Ho(\x(t))\big)^{\top} R^{-1} \big(\y(t)-\Ho(\x(t))\big)\Big)\,\d t.
\end{aligned}
\end{equation*}
Here, $\x_{0}$ is the initial state to be estimated, $\x^{\mathrm{b}}$ is its prior estimate, 
and $B_{\mathrm{b}}$ is the background-error covariance matrix. The operator $\Ho$ maps the model state $\x(t)$ at time $t$ to the observation space, 
$\y(t)$ denotes the observation at time $t$, and $R$ is the observation-error covariance matrix.

In the 4D-Var formulation, $\y(t)$ denotes the observations. In our control formulation, $\y(t)$ represents the reference or target trajectory, 
and the optimization variable is the control input $\u(t)$ rather than the initial state. 
Accordingly, the OPC cost function is written as follows
\begin{equation*}
\begin{aligned}
J(\u) = & \frac{1}{2}\int_{t_0}^{t_f} \Big(\u(t)^{\top}B^{-1}\u(t) +\big(\y(t)-\Ho(\x(t))\big)^{\top} C^{-1}\big(\y(t)-\Ho(\x(t))\big)\Big)\,\d t\\
&+\frac{\mu}{2}\int_{t_0}^{t_f} \sum_{i=1}^{p} \Big[\max\Big\{0,g_i\big(\x(t),\y(t)\big)\Big\}\Big]^2\,\d t.
\end{aligned}
\end{equation*}
The first term minimize the control effort, whereas the second term minimizes the deviations from the desired trajectory. 
We also include state penalty terms in the objective function, based on the constraint functions 
\begin{equation*}
g(\x,\y)=\big(g_{1}(\x,\y),\ldots,g_{p}(\x,\y)\big)^{\top}\in\R^{p},
\end{equation*}
where $\mu>0$ is the penalty parameter. 
For each constraint, the penalty is zero when $g_{i}\big(\x(t),\y(t)\big)\leq 0$ and positive when the constraint is violated. 
Note that we use the basic optimization concept of 4D-Var to develop the OPC framework, 
but the proposed approach is not a direct application of the standard 4D-Var algorithm.

In order to find an OPC input to follow a desired trajectory, we consider the following control problem of differential equations 
in the time interval $[t_{0},t_{f}]$:
\begin{equation}\label{problem1}
\begin{cases}
\text{min}\Big\{\frac{1}{2}\int_{t_0}^{t_f}\Big(\u(t)^{\top}B^{-1}\u(t)
+\big(\y(t)-\Ho(\x(t))\big)^{\top}C^{-1}\big(\y(t)-\Ho(\x(t)) \big)\Big)\d t\\
\qquad \quad+\frac{\mu}{2}\int_{t_0}^{t_f}\sum_{i=1}^{p}\Big[\max\left\{0,g_i\big(\x(t),\y(t)\big)\right\}\Big]^2\,\d t\Big\},\\
\frac{\d \x(t)}{\d t} = f\big(\x(t)\big) + A \u(t), \quad \x(t_{0})=\x_0,  \quad t \in [t_{0},t_{f}],
\end{cases}
\end{equation}
where $B\in\R^{m\times m}$ is a diagonal positive definite matrix and $C\in\R^{p\times p}$ is a symmetric positive definite matrix. 
They are weighting matrices. The function $\u(t)$ is the control input at time $t$, $\x(t)\in\R^{n}$ is the state variable at time $t$,
and $\y(t)\in\R^{p}$ is the reference trajectory, also at time $t$. 
The matrix $A\in\R^{n\times m}$ maps the control input to the state space, 
while the function $f:\R^{n}\to\R^{n}$ describes the uncontrolled dynamics of the system. 
The operator $\Ho$ maps the model state $\x(t)$ at time $t$ to the observation space. 
For direct tracking of the full state, $p=n$ and $\Ho$ becomes the identity operator.

\subsection{Necessary optimality conditions}\label{optimal_control}

The OPC theory determines an admissible control input that optimizes a defined cost function 
while avoiding violations of the state and control constraints.
Here, we apply this framework to reference-trajectory tracking as a data-driven feedback control problem, 
which we solve using an optimization procedure based on Pontryagin's maximum principle. 
The goal is to find the optimal admissible control trajectory
$\big\{\u(t)=\bigl(\u_1(t),\ldots,\u_m(t)\bigr)^\top \in\R^m\mid t\in[t_0,t_f]\big\}$
that minimizes the cost function,
\begin{equation}\label{objective_fun}
\begin{aligned}
J(\u) = & \frac{1}{2}\int_{t_0}^{t_f} \Big(\u(t)^{\top}B^{-1}\u(t) 
+\big(\y(t)-\Ho(\x(t))\big)^{\top} C^{-1}\big(\y(t)-\Ho(\x(t))\big)\Big)\,\d t\\
&+\frac{\mu}{2}\int_{t_0}^{t_f} \sum_{i=1}^{p} \Big[\max\big\{0,g_{i}\big(\x(t),\y(t)\big)\big\}\Big]^2\,\d t.
\end{aligned}
\end{equation}
The first term on the right hand side of \eqref{objective_fun} increases when the external input becomes large, 
while the second term increases when the model predicted state deviates from the control objective. 
We want to minimize the objective function in \eqref{objective_fun} to find the smallest control input 
to reduce the difference between the forecast state and the reference trajectory. 
The penalty term avoid violations of the state constraints. 
It is zero when all constraints $g_{i}\big(\x(t),\y(t)\big)\leq 0$ are satisfied and it adds a positive cost when a constraint is violated. 
The parameter $\mu$ controls the strength of the penalty, so a larger $\mu$ keeps the state closer to the feasible region.
For shortness, we set
$$
G_i(\x,\y)=\max\big\{0,g_{i}\big(\x,\y\big)\big\}.
$$

For a given constant $W>0$, we define
\begin{equation*}
\UU = \Big\{v\in\R^{m}\mid -W \leq v_i \leq W,\quad i=1,\ldots,m\Big\}.
\end{equation*}
The set of admissible control trajectories is
\begin{equation*}
\UU_{\ad} = \Big\{\u:[t_0,t_f]\to\R^m \;\text{measurable}\mid  \u(t)\in\UU \ \text{for a.e. } t\in[t_0,t_f]\Big\}.
\end{equation*}
Let $t\mapsto \lambda(t)\in\R^{n}$ be the adjoint variable. 
The objective function defined in \eqref{objective_fun} can be written as 
\begin{equation*}
\begin{aligned}
J(\u) &= \frac{1}{2}\int_{t_0}^{t_f}\Big(\u(t)^{\top} B^{-1} \u(t) + \big(\y(t)-\Ho(\x(t))\big)^{\top} C^{-1} \big(\y(t)-\Ho(\x(t))\big)\Big)\d t \\
&\quad + \int_{t_0}^{t_f} \lambda(t)^\top\Big(f(\x(t)) + A \u(t) - \frac{\d \x(t)}{\d t}\Big)\d t
+ \frac{\mu}{2}\int_{t_0}^{t_f} \sum_{i=1}^{p} G_i\big(\x(t),\y(t)\big)^2\,\d t.
\end{aligned}
\end{equation*}
If we define a Hamiltonian function by
\begin{equation}\label{Hamiltonian}
\begin{aligned}
\H(\x,\y,\u,\lambda)
&= \frac{1}{2}\u^{\top}B^{-1}\u + \frac{1}{2}\big(\y-\Ho(\x)\big)^{\top}C^{-1}\big(\y-\Ho(\x)\big) \\
&\quad + \frac{\mu}{2} \sum_{i=1}^{p} G_i(\x,\y)^2 +\lambda^\top\big(f(\x)+A\u\big),
\end{aligned}
\end{equation}
then, by an integration by parts, $J(\u)$ can be written as
\begin{equation*}
J(\u)=\int_{t_0}^{t_f}\Big[\H\big(\x(t),\y(t),\u(t),\lambda(t)\big)+\big(\lambda(t)^\top\big)'\,\x(t)\Big]\d t-\lambda(t_f)^\top \x(t_f)
+\lambda(t_0)^\top \x(t_0).
\end{equation*}

To derive optimality conditions, we note that $\UU$ is convex. 
We let $(\x^{*},\u^{*})$ be the optimal pair, with  $\u^*\in \UU_{\ad}$. 
Since the control domain is convex, the classical way to achieve the optimization goal is to use the convex perturbation method. 
More precisely, if $\u\in \UU_{\ad}$ is another arbitrary control, we define for $\varepsilon\in [0,1]$ a perturbed control by:
\begin{equation*}
\u^\varepsilon(t) = \u^*(t) + \varepsilon \big(\u(t)-\u^*(t)\big).
\end{equation*}
By the convexity of $\UU$ we have $\u^\varepsilon \in \UU_{\ad}$,  
which means that the perturbed control $\u^{\varepsilon}$ is also admissible. 
We then denote by $\x^{\varepsilon}$ the trajectory of the system associated with $\u^{\varepsilon}$. 
Since $\u^\varepsilon$ is admissible for $0\leq \varepsilon\leq1$ and $\u^*$ satisfies the first-order necessary condition for $J$ 
over the convex set $\UU_{\ad}$, the variational inequality is
\begin{equation*}
\frac{\d}{\d\varepsilon}J\big(\u^{\varepsilon}\big)\Big|_{\varepsilon=0} = 0.
\end{equation*}
Note that for simplicity, we have assumed that $\u^*$ and $\u$ belong to the interior part of $\UU_{\ad}$.
The directional derivative of the functional $J(\u^{\varepsilon})$ at $\u^{*}$ in the direction $\u-\u^*$ is given by the following
\begin{equation}\label{directional_derivative_corr}
\begin{aligned}
& \left. \frac{\d}{\d\varepsilon} J(\u^{\varepsilon}) \right|_{\varepsilon=0}  \\
&= \int_{t_0}^{t_f} \Bigg[ \bigg( \big(\lambda(t)^\top\big)' + \lambda(t)^\top [Df](\x^{*}(t)) 
- \big(\y(t)-\Ho(\x^{*}(t))\big)^{\top} C^{-1}[D\Ho](\x^*(t)) \\
&\qquad \qquad +\mu\sum_{i=1}^{p}  \, G_i\big(\x^{*}(t),\y(t)\big)\, [D_\x g_i]\big(\x^{*}(t),\y(t)\big) \bigg) 
\frac{\partial \x^{\varepsilon}(t)}{\partial \varepsilon}\Big|_{\varepsilon=0} \\ 
& \qquad\qquad + \Big( \u^{*}(t)^{\top} B^{-1} + \lambda(t)^\top A \Big) \frac{\partial \u^\varepsilon(t)}{\partial \varepsilon}
\Big|_{\varepsilon=0}  \Bigg] \d t
- \lambda(t_f)^\top \frac{\partial \x^\varepsilon(t_f)}{\partial \varepsilon}\Big|_{\varepsilon=0}= 0,
\end{aligned}
\end{equation}
where $\frac{\partial \u^{\varepsilon}(t)}{\partial \varepsilon}=\u(t)-\u^{*}(t)$. 

To eliminate the state-variation term, we choose the adjoint variable $\lambda(t)$ such that the coefficient of
$\left.\dfrac{\partial \x^{\varepsilon}(t)}{\partial {\varepsilon}}\right|_{\varepsilon=0}$ vanishes, that is
\begin{equation*}
\begin{aligned}
\big(\lambda(t)^\top\big)' = & - \lambda(t)^\top [Df](\x^{*}(t)) 
+ \big(\y(t)-\Ho(\x^{*}(t))\big)^{\top} C^{-1}[D\Ho](\x^*(t)) \\
& -\mu\sum_{i=1}^{p}  \, G_i\big(\x^{*}(t),\y(t)\big)\,[D_\x g_i]\big(\x^{*}(t),\y(t)\big),
\end{aligned}
\end{equation*}
with boundary condition $\lambda(t_{f})=0$.
Hence, \eqref{directional_derivative_corr} reduces to
\begin{equation*}
\left. \frac{\d}{\d\varepsilon} J(\u^{\varepsilon}) \right|_{\varepsilon=0}  
= \int_{t_0}^{t_f} \Big({B^{-1}}\u^{*}(t) +A^{\top} \lambda(t) \Big)^{\top}  
\big(\u(t)-\u^{*}(t)\big)\,\d t =0,
\end{equation*}
for any $\u\in\UU_{\ad}$.
By considering variations supported on measurable subsets of
$[t_0,t_f]$, the variational inequality implies
\begin{equation*}
\Big(B^{-1}\u^*(t)+A^\top\lambda(t)\Big)^\top \big(\u(t)-\u^*(t)\big)=0,
\end{equation*}
for all $\u\in\UU_{\ad}$ and for almost every $t\in[t_0,t_f]$.
Finally, by also considering the special case with $\u^*(t)$ on the boundary of $\UU$, 
one ends up with the solution
\begin{equation}\label{optimality_condition}
\u_i^*(t)=\min\Big\{W,\,\max\big\{-W,\,\big(-BA^{\top}\lambda(t)\big)_i\big\}\Big\},
\quad i=1,\ldots,m,
\end{equation}
for almost every $t\in[t_0,t_f]$.

Having obtained $\u^*$, we get the following forward-backward differential equations (FBDEs)
\begin{equation}\label{FBDEs}
\begin{cases}
\dfrac{\d \x^{*}(t)}{\d t} = f\bigl(\x^{*}(t)\bigr) + A \u^{*}(t), \quad \x^{*}(t_0)=\x_0, \\
\big(\lambda(t)^\top\big)' = - \lambda(t)^\top [Df](\x^{*}(t)) 
+ \big(\y(t)-\Ho(\x^{*}(t))\big)^{\top} C^{-1}[D\Ho](\x^*(t)) \\
\qquad \qquad \quad -\mu\sum_{i=1}^{p}  \, G_i\big(\x^{*}(t),\y(t)\big)\,[D_\x g_i]\big(\x^{*}(t),\y(t)\big),
\quad \lambda(t_f)=0.
\end{cases}
\end{equation}
Note that the above system can be rewritten in terms of the Hamiltonian \eqref{Hamiltonian}, namely
\begin{equation*}
\begin{cases}
\frac{\d \x^{*}}{\d t} = [D_\lambda\H]\big(\x^{*},\y,\u^{*},\lambda\big), \quad \x^{*}(t_0)=\x_0, \\
\frac{\d \lambda^\top}{\d t} = - [D_\x\H]\big(\x^{*},\y,\u^{*},\lambda\big), \quad \lambda(t_f) = 0.
\end{cases}
\end{equation*}
The system \eqref{FBDEs} be solved numerically with an iterative forward-backward method. 
In each iteration we integrate the state equation forward in time, the adjoint equation backward in time 
and then update the control using the optimality condition \eqref{optimality_condition}. 
We repeat this until the convergence criterion is satisfied, or until we have reached the prescribed number of iterations.

In practice we divide the time horizon into segments. 
The main reason for splitting the time horizon into segments is that solving the whole OPC problem on $[t_0, t_f]$ 
at once is computationally expensive. Thus, we can split the time horizon into $K$ equal subintervals as 
\begin{equation*}
[t_0, t_f] = \bigcup_{k=1}^{K} [t_{k-1}, t_k], \qquad t_0<t_1,...,t_{K} = t_{f}.
\end{equation*}
Accordingly,  we introduce local state and control variables $\x_{k}(t)$ and $\u_{k}(t)$ on each subinterval $[t_{k-1}, t_{k}]$.
We also set $\lambda_k$ for the adjoint variable on the same subinterval.
Then the cost function defined in the subinterval $[t_{k-1}, t_{k}]$ is 
\begin{equation*}
\begin{aligned}
J(\u_k) &= \frac{1}{2}\int_{t_{k-1}}^{t_k}\Big(\u_k(t)^{\top} B^{-1} \u_k(t) 
+ \big(\y(t)-\Ho(\x_k(t))\big)^{\top} C^{-1} \big(\y(t)-\Ho(\x_k(t))\big)\Big)\d t \\
&\quad + \frac{\mu}{2}\int_{t_{k-1}}^{t_k} \sum_{i=1}^{p} G_i\big(\x_k(t),\y(t)\big)^2\,\d t.
\end{aligned}
\end{equation*}
It follows that each local optimal control problem gives the optimal $\x^{*}_{k}(t)$ and $\u^{*}_{k}(t)$
as solutions of the FBDEs for $t\in [t_{k-1}, t_{k}]$ by
\begin{equation*}
\begin{cases}
\dfrac{\d \x_k^{*}(t)}{\d t} = f\bigl(\x_k^{*}(t)\bigr) + A \u_k^{*}(t), \quad \x_{k}^{*}(t_{k-1})=\x^{*}_{k-1}(t_{k-1}), \\
\big(\lambda_k(t)^\top\big)' = - \lambda_k(t)^\top [Df](\x_k^{*}(t)) 
+ \big(\y(t)-\Ho(\x_k^{*}(t))\big)^{\top} C^{-1}[D\Ho](\x_k^*(t)) \\
\qquad \qquad \quad -\mu\sum_{i=1}^{p}  \, G_i\big(\x_k^{*}(t),\y(t)\big)\,[D_\x g_i]\big(\x_k^{*}(t),\y(t)\big),
\quad \lambda_k(t_k)=0, \\
\u_{k,i}^*(t)=\min\Big\{W,\,\max\big\{-W,\,\big(-BA^{\top}\lambda_k(t)\big)_i\big\}\Big\},
\quad i=1,\ldots,m,
\end{cases}
\end{equation*}
with the convention that $\x^*_0(t_0)= \x_0$.
Note that the conditions $\x_{k}^{*}(t_{k-1})=\x^{*}_{k-1}(t_{k-1})$ ensure the continuity of the 
optimal solution.

\subsection{Numerical setup}

In this section, we outline the numerical experiments to evaluate the proposed OPC method. 
The main objective is to track a given reference trajectory. 
For this, we use the Lorenz--63 system defined in equation~\eqref{lorenz63} with $n=m=p=3$. 
For problem~\eqref{problem1}, we define the constraint functions as
\begin{equation*}
g_{i}\big(\x,\y\big) = \big(\x_i-\y_i\big)^2-\big(\x_{0,i}-\y_{0,i}\big)^2, \qquad i=1,2,3,
\end{equation*}
where $x_{0,i}$ and $y_{0,i}$ are respectively the components of the initial conditions.
Observe that the penalty function ensure that the distance between the state and the reference trajectory
is comparable to the distance between the initial points.
Note that the observations $\y(t)$ are generated by the system itself. 

In the sequel and instead of the notation $\x=(\x_1,\x_2,\x_3)^\top$ for the state, we use the notation
$\x=(x,y,z)^{\top}$, where $x$, $y$, and $z$ correspond 
to the Lorenz--63 system \eqref{lorenz63} variables. 
Following \cite{Liu2026, Miyoshi2022}, the initial condition is randomly sampled from the uniform distribution on $[0,2]^3$. 
In all numerical experiments, the weighting matrices are set to $B=0.8\,I_{3}$, $C=0.5\,I_{3}$, and $A=I_3$, 
where $I_3$ is the $3\times3$ identity matrix. 
We also set the value of the penalty parameter $\mu=0.1$. 

Let $\u=(\u_x,\u_y,\u_z)^{\top}$ denote the control input, where $\u_{x}$, $\u_{y}$ and $\u_{z}$ 
act on the variables of $x$, $y$, and $z$ respectively. 
Because the control is introduced into the continuous-time system $\frac{\d \x(t)}{\d t}=f(\x(t))+A\u(t)$, 
its contribution to one numerical state update with time step $\Delta t$ is 
$$
\d_x(t)=\u_x(t)\,\Delta t, \,\, \d_y(t)=\u_y(t)\,\Delta t, \,\text{ and } \d_z(t)=\u_z(t)\,\Delta t.
$$
In the implementation, the time step $\Delta t$ has been set to $0.01$. 
We thus have the Euclidean magnitude of the perturbation at time $t$ given by 
$$
\D_{t}=\sqrt{\d_x(t)^2+\d_y(t)^2+\d_z(t)^2}.
$$ 
Its maximum value throughout the simulation period is denoted by 
$$
\D_{\max}=\max_{t\in[t_0,t_f]}\D_{t}.
$$
Subsequently, these definitions will allow us to compare our results with previous studies, 
where a perturbation vector $\bigl(\d_{x}(t),\d_{y}(t),\d_{z}(t)\bigr)$ with the Euclidean norm $\D_{t}$ is added directly to the state.

As already mentioned at the end of Section \ref{optimal_control}, in practice the interval $[t_0,t_f]$ is too long.
In the subsequent experiments, we fix $t_0=0$, $t_f=2000$, and subdivide this interval of time into
subintervals of length $100$. Accordingly, the parameter $K$ introduced in the last part of Section \ref{optimal_control} is
equal to $20$.

In the following experiments, we compute the Mean Euclidean Error (MEE) for each allowed perturbation $\D_{\max}$. 
This provide an information on the tracking accuracy as a function of $\D_{\max}$. 
This error is computed as by the formula 
\begin{equation*}
\mathrm{MEE}(\D_{\max}) = \frac{1}{sK} \sum_{j=1}^{s}\sum_{k=1}^{K} \Big\|\Ho\big(\x^{*,(j)}(t_k;\D_{\max})\big)-\y(t_k)\Big\|_2,
\end{equation*}
where $\x^{*,(j)}(t;\D_{\max})\in\R^{n}$ denotes the controlled trajectory obtained from the $j^{\rm th}$ initial condition with
perturbation $\D_{\max}$, and $\y(t)\in\R^{n}$ denotes the reference trajectory. 
The parameter $s$ is the number of initial conditions that lead to successful runs, 
and $K$ is the number of evaluated time steps. 
Here, a successful run means that the reference trajectory and the controlled trajectory stay simultatenously
on the same wing of the butterfly attractor.
The same evaluation time steps are used for all initial conditions and all values of $\D_{\max}$.

\subsection{Experiment: Tracking a reference trajectory}\label{experiment 1}

\begin{figure}[H]
    \centering
    \begin{overpic}[width=0.45\textwidth,height=0.30\textheight]{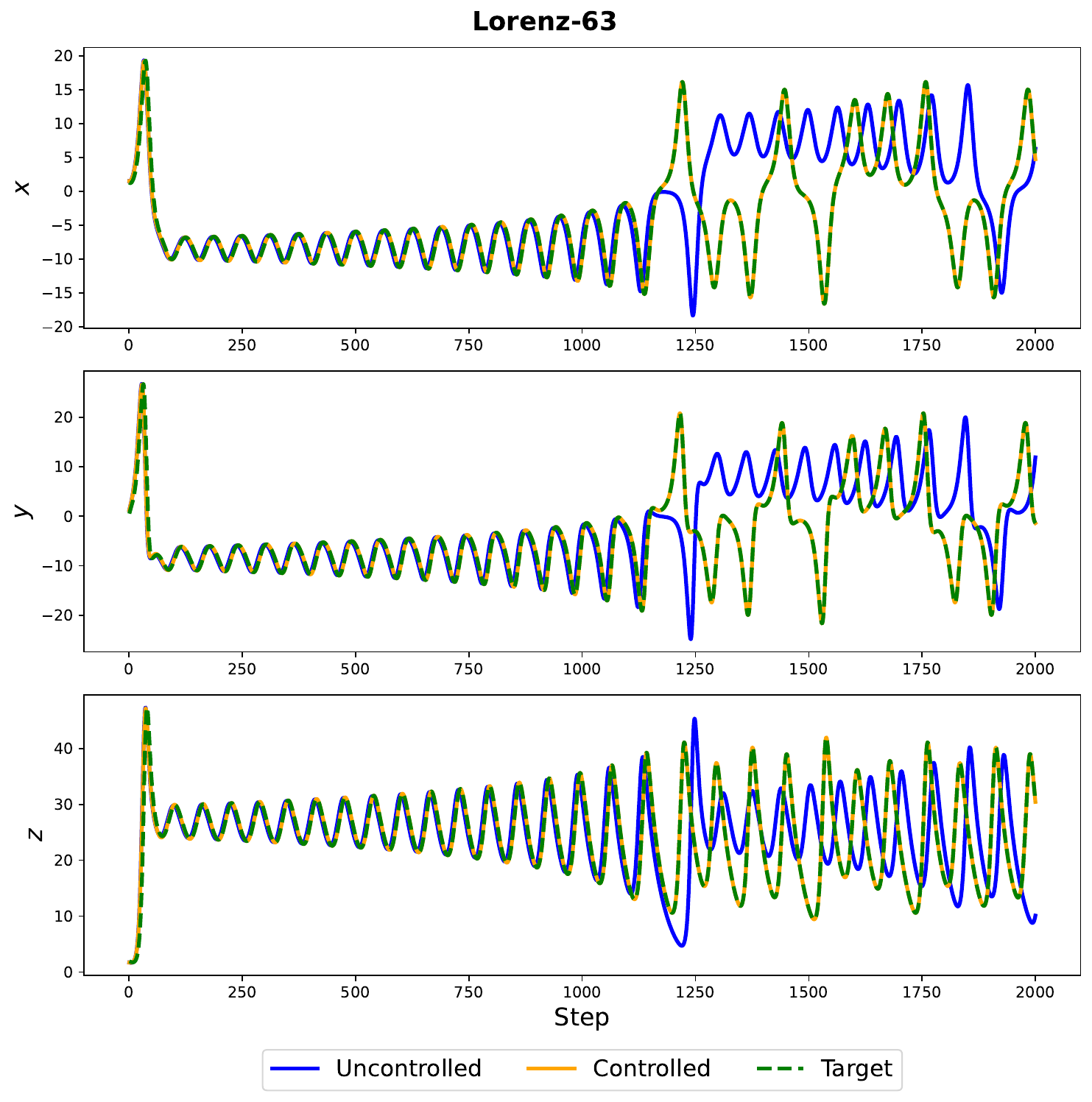}
    \put(50,-5){\textbf{(a)}}
    \end{overpic}
    \begin{overpic}[width=0.45\textwidth,height=0.30\textheight]{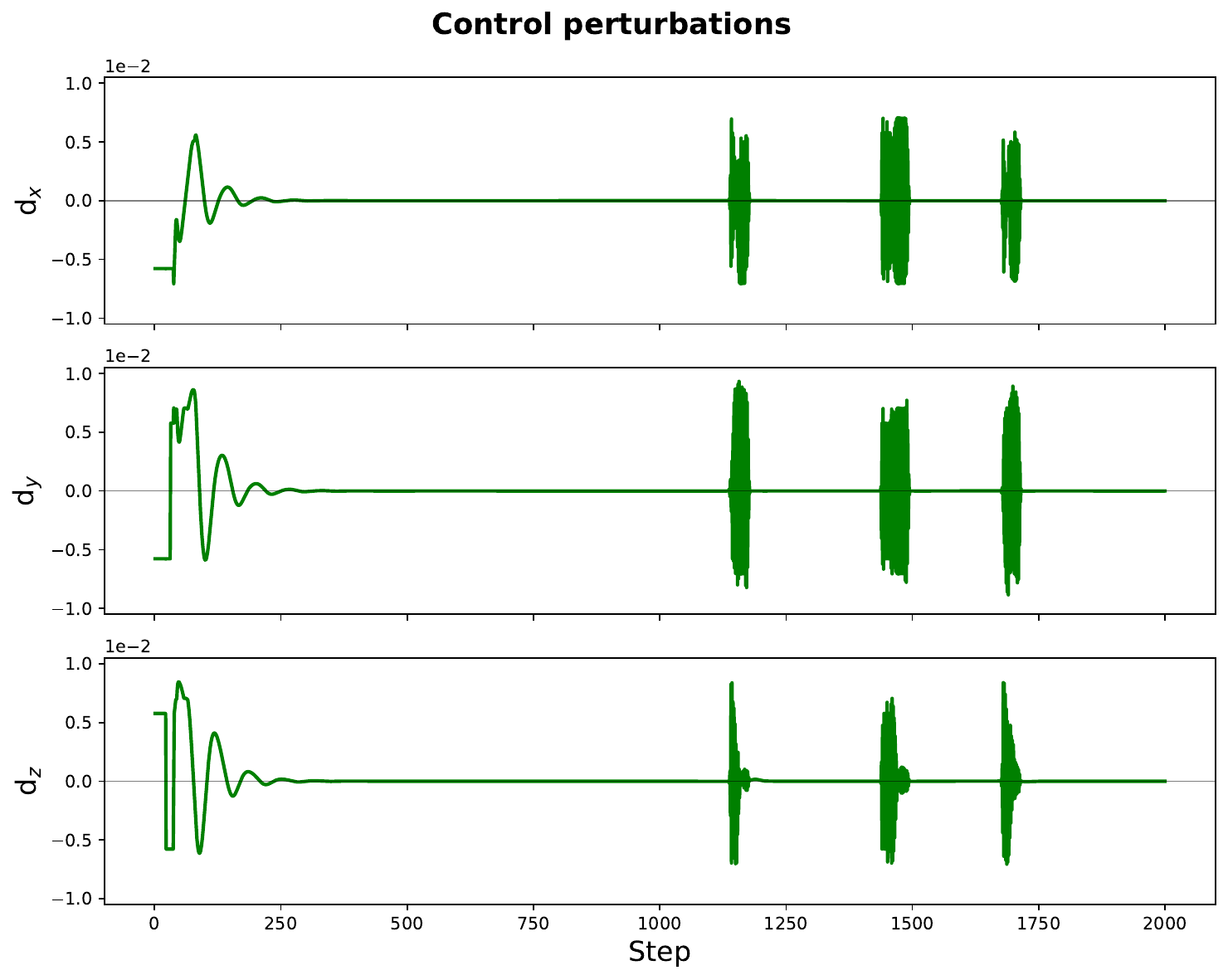}
     \put(50,-5){\textbf{(b)}}
    \end{overpic}
    \vspace{0.5cm}
  \caption{(a) Controlled and reference trajectories and (b) the corresponding control inputs for $\D_{\max}=0.01$.}
    \label{desired_control}
\end{figure}

In this experiment, we generate the reference trajectory by
\begin{equation}\label{observation}
\frac{\d \y(t)}{\d t} = f\big(\y(t)\big), \quad \y(0)=\y_{0}, \quad t \in [t_{0},t_{f}].
\end{equation}
Therefore, we use the Lorenz--63 model \eqref{lorenz63} to generate both the controlled and the reference trajectories. 
We independently sample their initial conditions from the uniform distribution on $[0,2]^3$. 
Thus, the two trajectories start from different initial states. 
Without control, the trajectories separate quickly because the Lorenz--63 system is chaotic and highly sensitive to initial conditions. 
The trajectory generated by system \eqref{observation} is our reference trajectory. 
Our objective is to control the other trajectory so that it follows the reference trajectory, 
while keeping the control input as small as possible. 
In Figure~\ref{desired_control}(a), we show the reference trajectory as a green dashed line, 
the controlled trajectory as a gold line, and the uncontrolled trajectory as a blue line, 
for the state variables $x$, $y$, and $z$ of the Lorenz--63 system~\eqref{lorenz63}. 
Figure~\ref{desired_control}(b) shows the magnitude of the optimal control applied to each corresponding state variable.

In Figure~\ref{desired_control}(a), we see that the controlled trajectory closely follows the target trajectory in all three state components. 
Since the two systems start from different initial conditions, the control input keeps the controlled trajectory accurately 
tracking the reference trajectory. 
The control inputs also remain relatively small, showing that the target trajectory can be followed 
without applying unnecessarily large interventions.

\begin{figure}[H]
    \centering
    \begin{overpic}[width=0.90\textwidth,height=0.30\textheight]{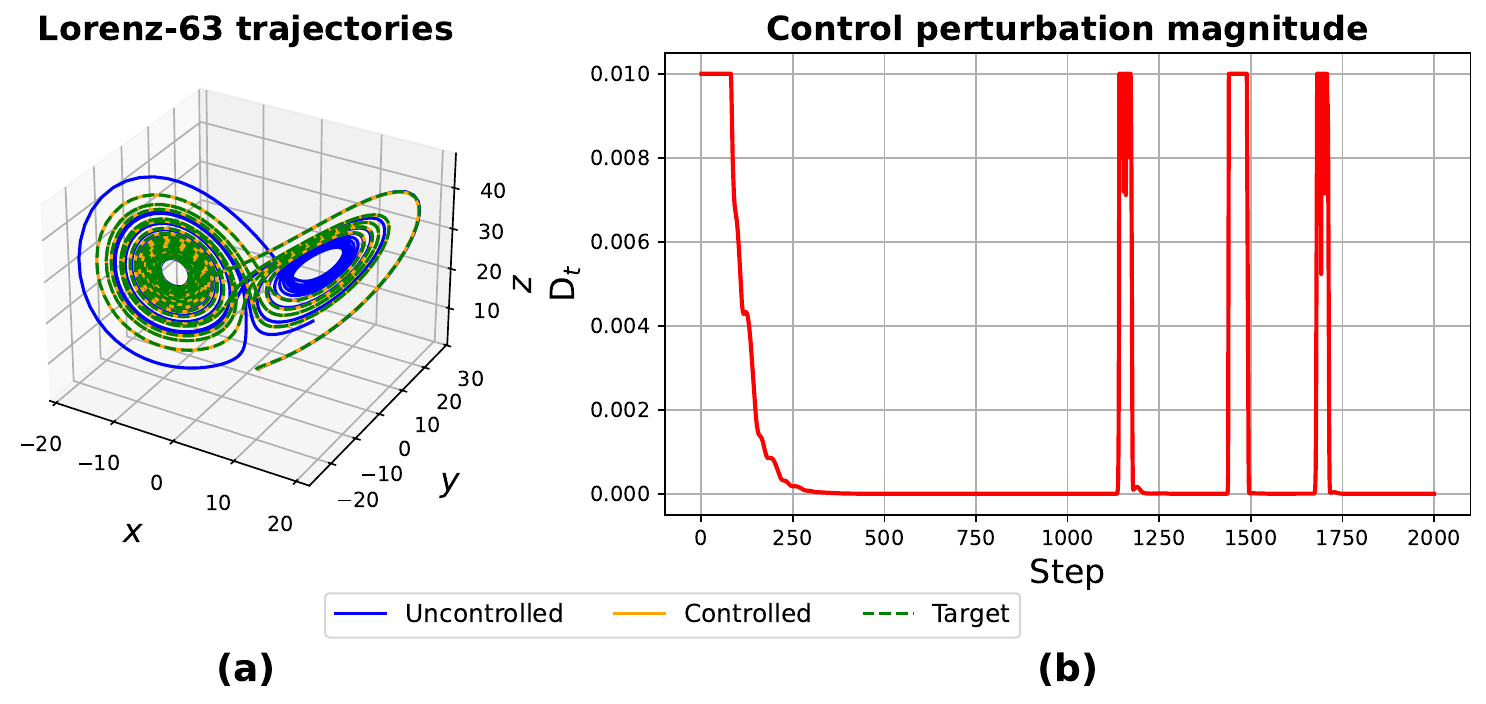}
    \end{overpic}
  \caption{(a) Three-dimensional controlled and reference trajectories and (b) the state perturbation magnitude $\D_{t}$ with $\D_{\max}=0.01$.}
    \label{desired_control3D}
\end{figure}

Figure~\ref{desired_control3D} shows the controlled and target trajectories in the three-dimensional state space, 
together with the magnitude of the perturbation. 
The small values of $\D_{t}$ show that accurate tracking is achieved using only very small state perturbations. 
The perturbation magnitude is close to zero when it is not needed and becomes large only when it is needed. 
Therefore, the proposed method achieves the goal in this experiment and removes the chaotic behavior from the system 
with small perturbations of the system variables.

\begin{figure}[H]
\centering
\begin{overpic}[width=0.45\textwidth,height=0.20\textheight]{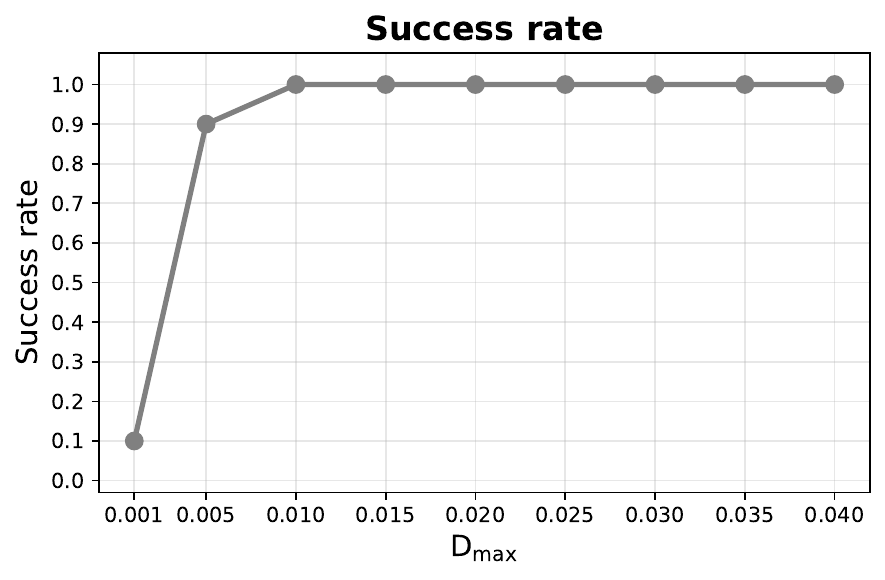}
\put(45,-5){\textbf{(a)}}
\end{overpic}
\begin{overpic}[width=0.45\textwidth,height=0.20\textheight]{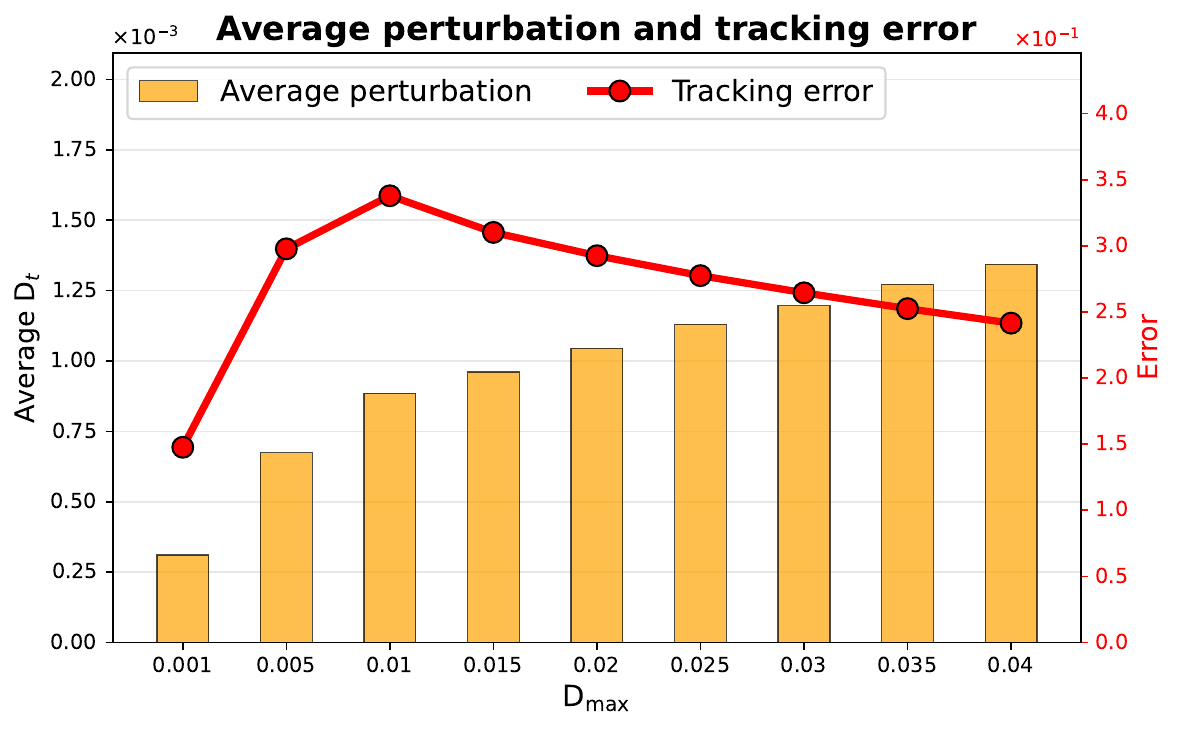}
\put(50,-5){\textbf{(b)}}
\end{overpic}
\vspace{0.3cm}
\caption{Tracking of generated reference trajectories: (a) control success rate, (b) average state perturbation magnitude $\D_t$, 
and mean Euclidean error for different values of $\D_{\max}$. The averages and error in (b) plot estimated only  based successful runs.}
\label{Success_rate_ge}
\end{figure}
Figure~\ref{Success_rate_ge}(a) shows the success rate for each value of $\D_{\max}$. 
The bars in Figure~\ref{Success_rate_ge}(b) show the average perturbation magnitudes and the red line shows the MEE, 
estimated using only successful experiments. 
The success rate is $0.1$ for $\D_{\max}=0.001$ and increases to $0.9$ for $\D_{\max}=0.005$. 
The rate is $1$ for all the experiments for the $\D_{\max}\geq0.01$. 

The average perturbation increases from approximately $0.0003$ for the $\D_{\max}=0.001$ to $0.00134$ for the $\D_{\max}=0.04$. 
The MEE initially increases from about $0.15$ to $0.34$ for the first three values of $\D_{\max}$. 
These averages include one successful run for the $\D_{\max}=0.001$, $9$ for the $\D_{\max}=0.005$, 
and all ten for the $\D_{\max}\geq0.01$. 
Thus, the initial increase shows that the small values of $\D_{\max}$ limit the control ability to reduce the error. 
The small MEE at $\D_{\max}=0.001$ does not indicate better overall performance because it is calculated from only one successful run. 
For $\D_{\max}\geq 0.01$ all ten runs succeed and the MEE decreases to approximately $0.24$ as the average perturbation increases. 
For larger values of $\D_{\max}$, the average perturbation increases and the MEE decreases, while the success rate remains at $100\%$.
Therefore, these results suggest that reducing the tracking error requires a larger average perturbation.

\section{Predictive control of dynamical systems}\label{predictive_control}

In this section, we want to keep the state of a dynamical system in a desired region without following any predefined reference trajectory. 
We obtain the controlled dynamics by perturbing the system dynamics with a control input. 
We determine these inputs by solving an optimal control problem. 
To avoid unnecessary control actions and perturbations, 
we activate the control only when the system approaches an undesired regime transition. 
When control is not needed, we set the input to zero and allow the system to follow its natural dynamics. 
Therefore, we do not apply the control for fixed times, but instead 
we activate it for a limited period based on the state of the system.

Let us denote by $T^k=[t_0^k,t_f^k]$ the $k^{\rm th}$-interval of time during which
a control is active. The duration or time window of this active control is given by 
\begin{equation*}
\T=t_f^{k}-t_{0}^{k},
\end{equation*}
and does not depend on $k$.
In the sequel, we have to define the start and the end of an active window (or more precisely
when $T^k$ is located in time), and what is the controlled action taking place during the interval $T^k$.
For simplicity, we always assume that $t_f^k\leq t_0^{k+1}$, and set the control input to $0$
outside the active control intervals. 
Thus, the objective is to determine an optimal control $\u$ during each active interval 
that prevents the system from leaving the desired regime while minimizing the required control effort.
Simultaneously, this process will determine the initial time $t_0^k$.

The optimal control problem over the active control interval $T^k$ is formulated as follows:
We look for $\min_{\u\in\U_{\ad}} J_k(\u)$ with
\begin{equation}\label{problem_2}
\begin{aligned}
J_k(\u)= & \frac{1}{2}\int_{t_0^k}^{t_f^k}
\Big(\u(t)^{\top}B^{-1}\u(t) -\x(t)^{\top}C^{-1}\x(t)\Big)\,\d t\\
&+\frac{\mu}{2}\int_{t_0^k}^{t_f^k} \sum_{i=1}^{p} \Big[\max\big\{0,-h_i\big(\x(t)\big)\big\}\Big]^2\,\d t+\phi\bigl(\x(t_f^k)\bigr),
\end{aligned}
\end{equation}
subject to the differential equation
$$
\frac{\d \x(t)}{\d t}=f\big(\x(t)\big)+A\u(t),
$$
while $\u(t)=0$ when $t\notin\bigcup_k T^k$.
Here, $B\in\R^{m\times m}$ is diagonal and positive definite, 
$C\in\R^{n\times n}$ is symmetric and positive definite, and $\mu>0$. 
The state variable at time $t$ is $\x(t)\in\R^{n}$, the control input at time $t$ is $\u(t)\in\R^{m}$, 
and $\phi\big(\x(t_f^k)\big)$ is a terminal penalty associated with the state at the end of the $k^{\rm th}$ active control interval. 
The state constraints are incorporated into the objective through
a penalty term containing $p$ components. 
The constraint functions form the column vector $h(\x)=\big(h_1(\x),\ldots,h_p(\x)\big)^{\top}\in\R^{p}$. 
For each component, the penalty is zero when $h_i(\x)\geq 0$ and positive when $h_{i}(\x)<0$. 
Note that the second term in the cost function is negative, so a large magnitude of $\x$ decreases the cost function. 

\subsection{Necessary optimality conditions}

Our aim is to solve the state-constrained optimal control problem $\min_{\u\in\U_{\ad}} J_k(\u)$ with
$J_k(\u)$ given by \eqref{problem_2} over each finite active control interval $T^k$.
We activate this control if the forecast shows that the system is about to violate a constraint. 
We then solve the finite-horizon optimization problem and apply the control for limited time steps before the violation occurs. 

To be more concrete, we introduce the following terminal penalty function by
\begin{equation*}
\phi(\x(t^k_f))=\sum_{i=1}^{p}w_{i}\Big[\Big(\max\big\{0, \x_{i}(t^k_f)-\x_{i}^{\m}\big\}\Big)^{2} 
+ \Big(\max\big\{0, \x_{i}^{\l}- \x_{i}(t^k_f) \big\}\Big)^{2} \Big],
\end{equation*}
where $\x_{i}^{\l}$ and $\x_{i}^{\m}$ are fixed lower and upper bounds of the $i^{\rm th}$ state component,
and $p\leq n$.
These values define the desired target region at final time. 
The quantity $w_{i}$ is the $i^{\rm th}$ diagonal entry of the terminal weighting matrix 
$\W=\operatorname{diag}(w_{1},\ldots,w_{p})$. 

We define the Hamiltonian function as 
\begin{equation*}
\H(\x,\u,\lambda) =   \frac{1}{2} \u^{\top}B^{-1}\u-\frac{1}{2}\x^{\top}C^{-1}\x + 
\frac{\mu}{2} \sum_{i=1}^{p} \Big[\max\big\{0,-h_i(\x)\big\}\Big]^2
+ \lambda^{\top} \big(f(\x) + A \u \big).
\end{equation*}
The derivation of the necessary conditions for the above problem is the same as that derived in Section~\ref{optimal_control}. 
Suppose that $\big(\x^{*},\u^{*}\big)$ is an optimal state-control pair for the above problem on the fixed interval 
$[t^k_0,t^k_f]$. 
Using the same procedure as in Section~\ref{optimal_control}, we obtain the following FBDEs system
\begin{equation*}
\dfrac{\d \x^{*}(t)}{\d t} = [D_\lambda\H]\big(\x^{*}(t),\u^{*}(t),\lambda(t)\big) = f\bigl(\x^{*}(t)\bigr) 
+ A \u^{*}(t), \quad \x^{*}(t^k_0)=\x^k_0, 
\end{equation*}
and the adjoint equation as 
\begin{equation*}
\begin{aligned}
\frac{\d \lambda(t)^\top}{\d t}  
&= - [D_{\x}\H]\big(\x^{*}(t),u^{*}(t),\lambda(t)\big)\\ 
&=-\lambda(t)^{\top}[Df](\x^{*}(t))+\x^{*}(t)^{\top}C^{-1}
+\mu\sum_{i=1}^{p}\max\bigl\{0,-h_i(\x^{*}(t))\bigr\}[D h_{i}]\big(\x^{*}(t)\big).
\end{aligned}
\end{equation*}
The final condition of the adjoint equation is $\lambda\big(t^k_f\big)=\Big([D\phi]\big(\x^{*}(t^k_f)\big)\Big)^{\top}$.
Therefore, we have 
\begin{equation*}
\lambda_{i}\bigl(t^k_f\bigr)=
\begin{cases}
2w_i\big[\max\big\{0,\,\x_{i}^{*}(t^k_f)-\x_{i}^{\m}\big\}
-\max\big\{0,\,\x_{i}^{\l}-\x_{i}^{*}(t^{c}_{f,k})\big\}\big], & i=1,\ldots,p,\\
0, & i=p+1,\ldots,n.
\end{cases}
\end{equation*}
At the end of the day, the optimality condition reads for a.e. $t\in[t^k_0,t^k_f]$
\begin{equation}\label{optimality_condition_p2}
\u_{i}^{*}(t)=\min\Bigl\{W,\,\max\bigl\{-W,\,[-BA^{\top}\lambda(t)]_{i}\bigr\}\Bigr\},
\quad i=1,\ldots,m.
\end{equation}
Note that this expression is similar to the one obtained in \eqref{optimality_condition}.

\subsection{Numerical results}

In this section, we perform numerical experiments of the above setup using the Lorenz--63 system defined in \eqref{lorenz63}. 
Here, $n=m=3$, and the state vector is $\x(t)=\big(\x_{x}(t),\x_{y}(t),\x_{z}(t)\big)^{\top}$,
where $\x_{x}(t)=x(t)$, $\x_{y}(t)=y(t)$, and $\x_{z}(t)=z(t)$ are the corresponding variables of the Lorenz--63 system. 
The indices $i=1,2,3$ correspond to the $x$, $y$, and $z$ components, respectively. 
The time-step size is $\Delta t=0.01$, and each initial condition is randomly sampled from $[0,2]^3$ \cite{Liu2026,Miyoshi2022}. 

The constraint function $h_{i}\big(\x(t)\big)$ determines when to activate the control. 
We consider two choices of constraint functions. 
For \emph{zero-triggered optimal control} (ZOPC), we set 
$$
h_{i}\big(\x(t)\big)=\x_{i}(t), \quad i=1,2,3,
$$ 
which means $p=3$.
In this case, we activate the control when the forecast indicates that at least one state component reaches zero. 
For \emph{early-triggered optimal control} (EOPC), we set 
$$
h_{i}(\x(t))=\x_{i}(t)-\x_{i}^{\min}, \quad i=1,2,3,
$$ 
where $\x_{i}^{\min}>0$ represents a safety threshold, see also Figure~\ref{OPC_framework}. 
This condition activates the control when the forecast indicates that at least one state component decreases to its safety threshold, 
before reaching zero. 
We use the penalty parameter $\mu=0.01$, and we set $\x^{\min}=(3.0,3.0,21.0)^{\top}$, $\x^{\l}=(6.0,6.0,21.0)^{\top}$, 
and $\x^{\m}=(10.0,10.0,30.0)^{\top}$. 
For the matrices $B$, $C$, and $\W$, we use the diagonal forms $B=C=0.01\,I_3$ and $\W=0.005\,I_3$, where $I_3$ is the $3\times3$ identity matrix. 

\begin{figure}[httb]
    \centering
    \begin{overpic}[width=0.9\textwidth,height=0.2\textheight]
    {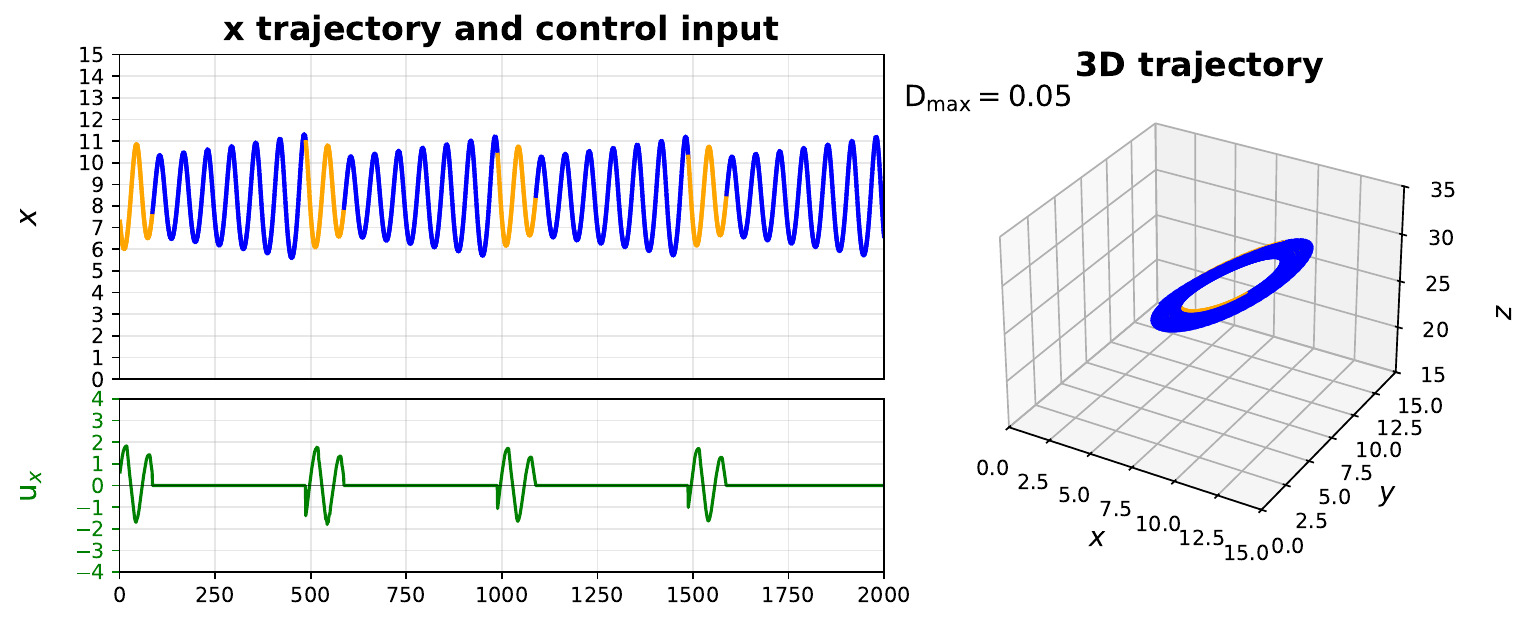}
    \end{overpic}
       \begin{overpic}[width=0.9\textwidth,height=0.2\textheight]
    {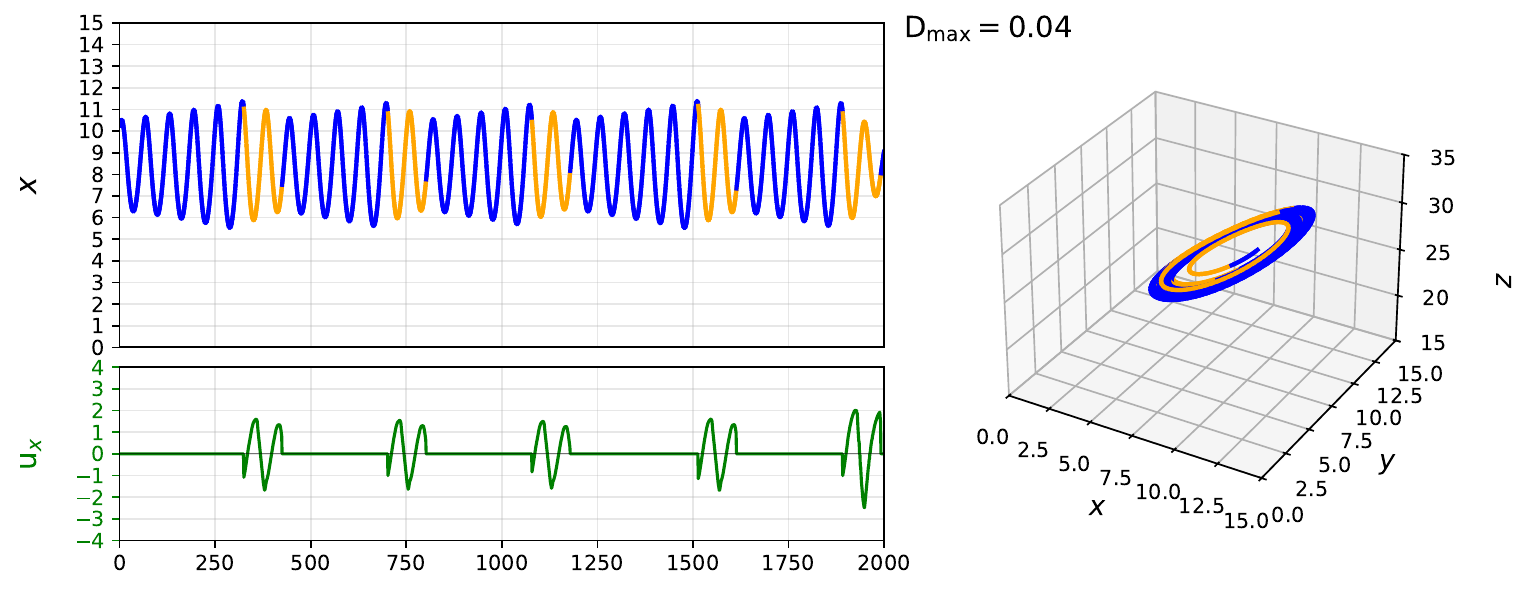}
    \end{overpic}
          \begin{overpic}[width=0.9\textwidth,height=0.2\textheight]
    {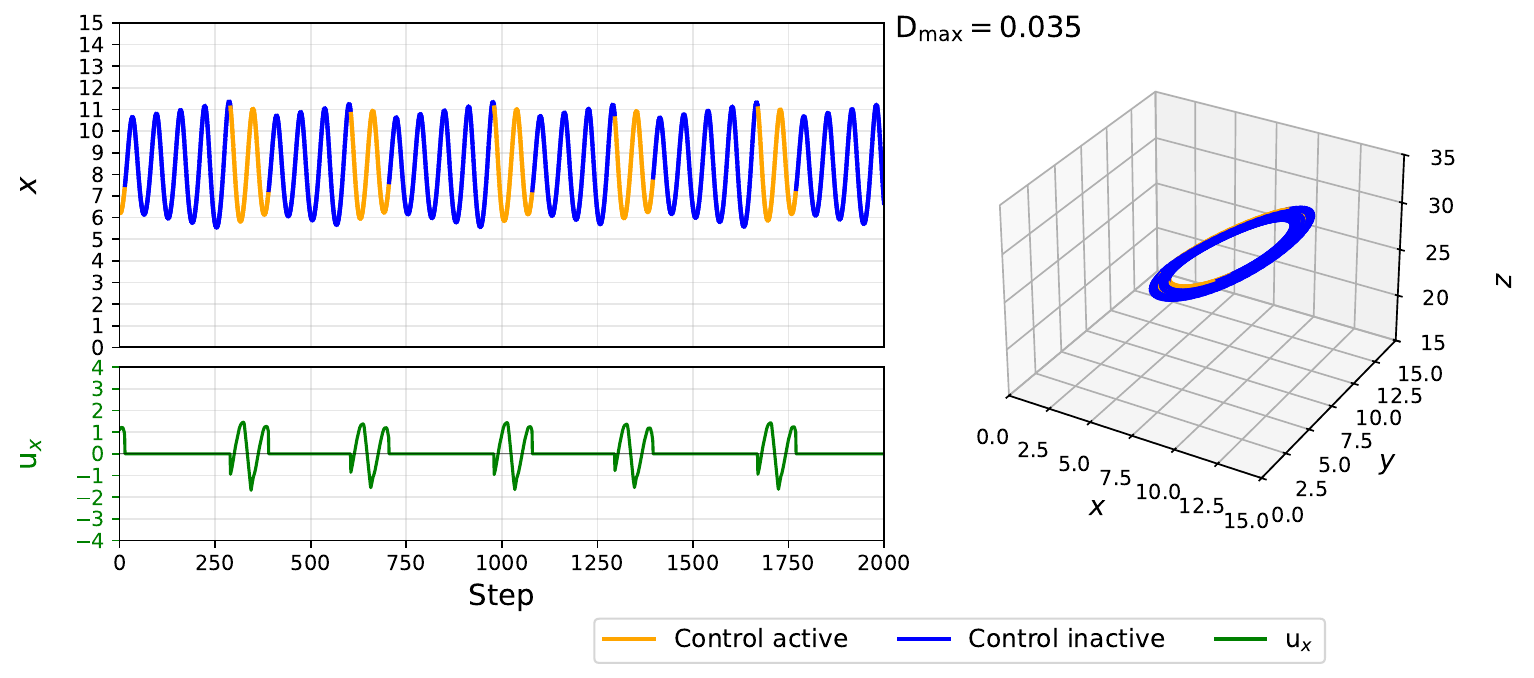}
    \end{overpic}
    \caption{Controlled $x$-trajectories obtained using EOPC with $\D_{\max}=0.05,\, 0.04 \text{ and } 0.035$.}
    \label{control_state_EOPC}
\end{figure}

Figure~\ref{control_state_EOPC} shows the trajectory of the $\x_x\equiv x$ variable of the Lorenz model controlled by EOPC, 
together with the corresponding perturbation magnitude $\u_{x}$, for $\D_{\max} = 0.05$, $0.04$, and $0.035$. 
The control acts on the trajectory during the orange segments and is zero during the blue segments. 
The control magnitude is very small, and it acts only for a short time. 
When $\D_{\max}$ is large, the control acts only a few times. 
When $\D_{\max}$ is small, the control acts more often. 
However, the magnitude of $\u_{x}$ is almost the same for all values of $\D_{\max}$. 
The corresponding three-dimensional trajectories are shown on the right side. 

\begin{figure}[httb]
    \centering
    \begin{overpic}[width=0.9\textwidth,height=0.2\textheight]
    {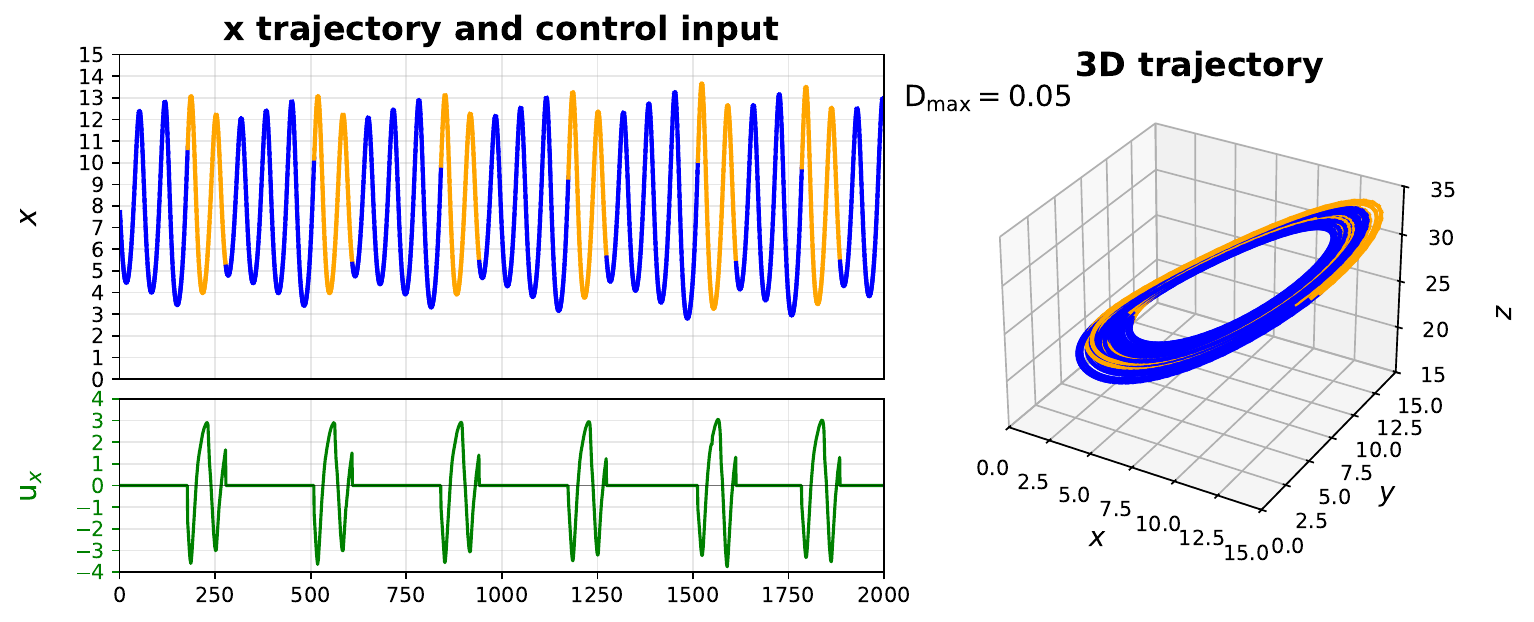}
    \end{overpic}
       \begin{overpic}[width=0.9\textwidth,height=0.2\textheight]
    {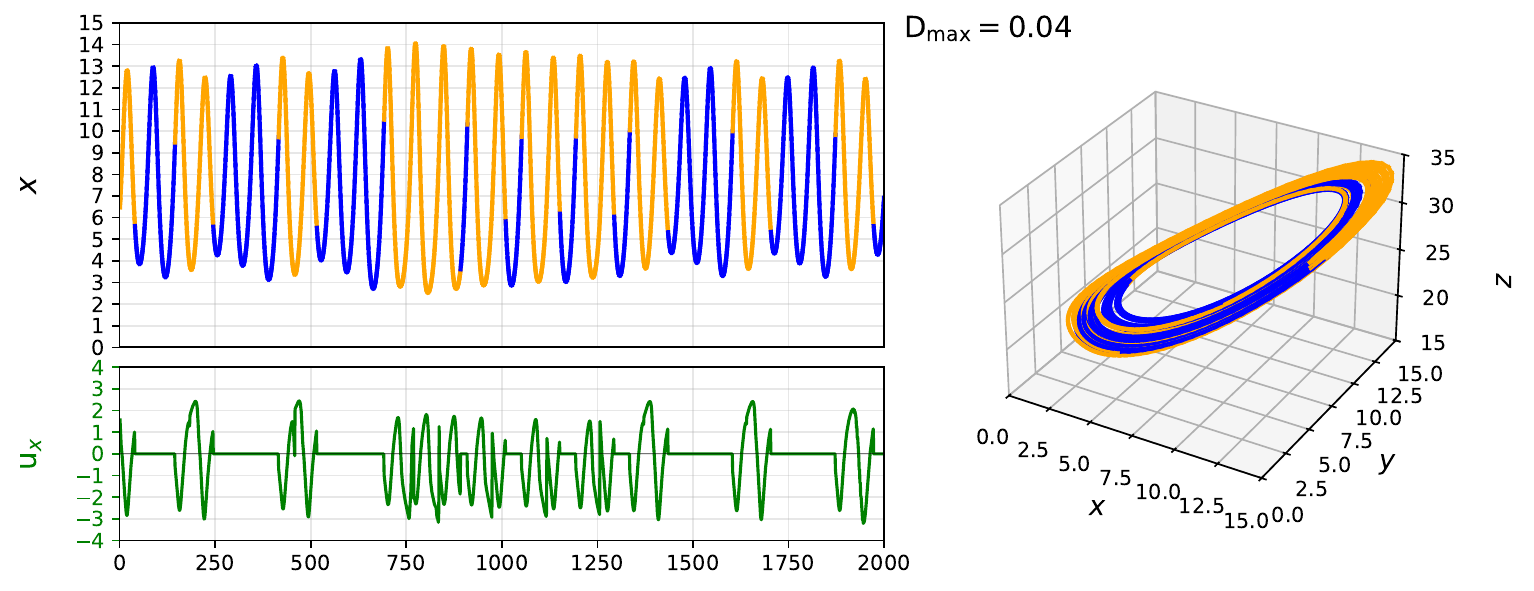}
    \end{overpic}
          \begin{overpic}[width=0.9\textwidth,height=0.2\textheight]
    {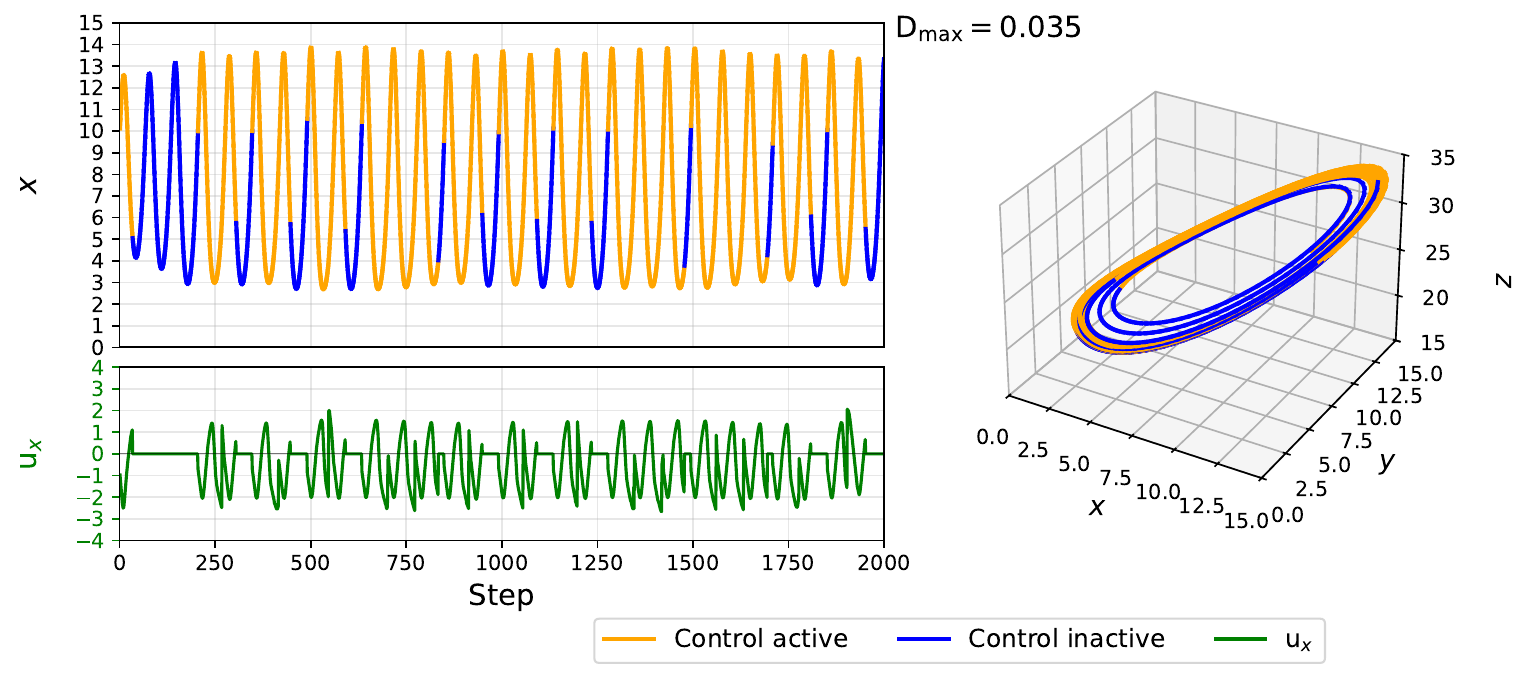}
    \end{overpic}
    \caption{Controlled $x$-trajectories obtained using ZOPC with $\D_{\max}=0.05,\, 0.04 \text{ and } 0.035$.}
    \label{control_state_ZOPC}
\end{figure}

Similarly, Figure~\ref{control_state_ZOPC} shows the trajectory of the $x$ variable of the Lorenz model controlled by ZOPC, 
together with the corresponding perturbation magnitude $\u_{x}$, for $\D_{\max} = 0.05$, $0.04$, and $0.035$. 
As before, the control acts on the trajectory during the orange segments and is zero during the blue segments. 
The control magnitude is slightly larger than for EOPC, and the control acts for a longer time 
(successive time windows of control). 
The amplitude of the variable $x$ is also larger. 
When $\D_{\max}$ is small, the control is active for most of the time. 
This is because ZOPC waits until the forecast state is about to change region, and then it becomes active. 
The corresponding three-dimensional trajectories are shown on the right side. 
The loops of the 3D trajectory are also slightly bigger than those of the EOPC trajectory.

\begin{figure}[htbp]
    \centering
    \begin{overpic}[width=0.49\textwidth,height=0.27\textheight]
    {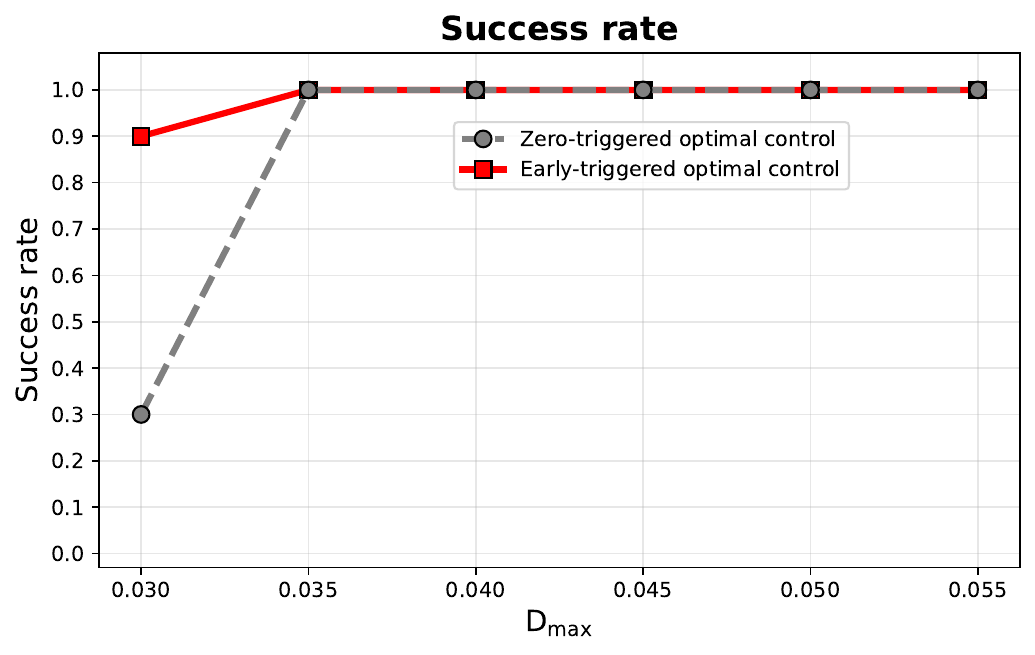}
    \put(50,-5){\textbf{(a)}}
    \end{overpic}
    \hfill
    \begin{overpic}[width=0.49\textwidth,height=0.27\textheight]
    {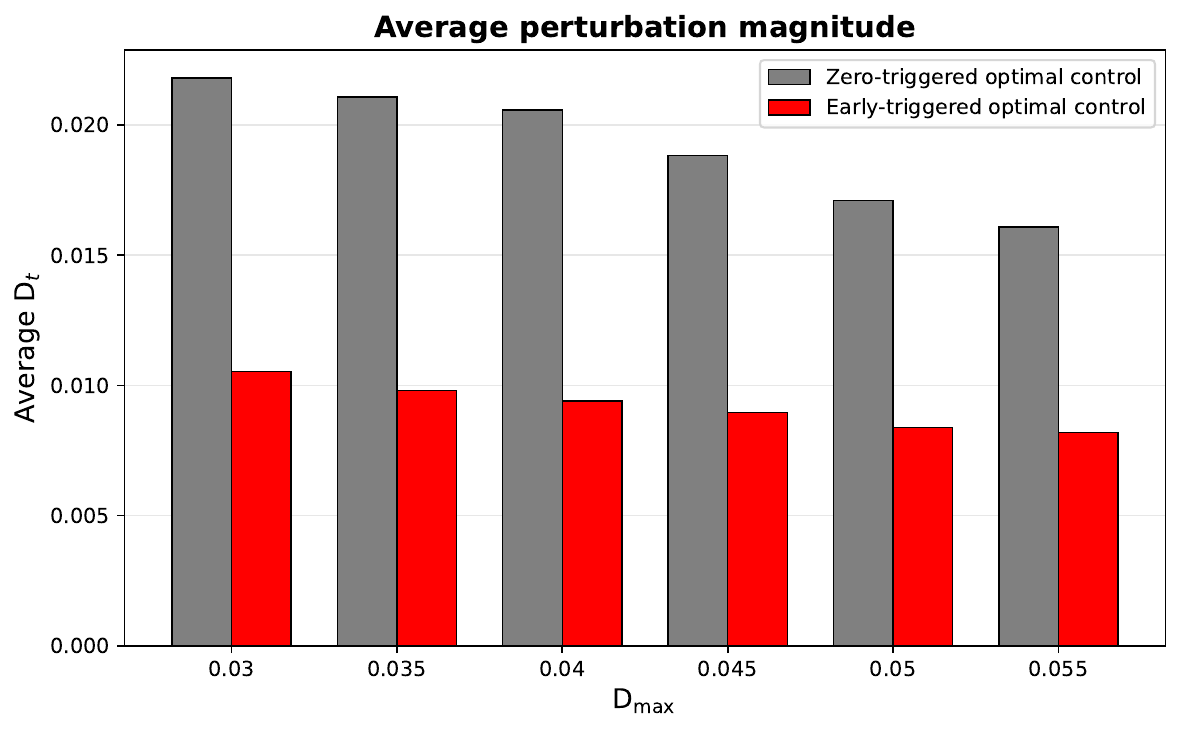}
    \put(50,-5){\textbf{(b)}}
    \end{overpic}
    \vspace{0.3cm}
    \caption{(a) Control success rate and (b) average perturbation magnitude for different values of $\D_{\max}$ for ZOPC and EOPC.}
    \label{Success_rate_100steps}
\end{figure}

Figure~\ref{Success_rate_100steps}(a) shows the success rate for different values of the perturbation limit $\D_{\max}$,
for EOPC and for ZOPC. 
The success rate gives the percentage of experiments that achieve the control objective, namely staying 
on one wing of the butterfly attractor.
For each value of $\D_{\max}$, we performed 10 experiments with a control window $\tau$ of 100 time steps. 
The gray and red curves correspond to ZOPC and EOPC, respectively. 
For $\D_{\max} = 0.030$, ZOPC and EOPC give success rates of $30\%$ and $90\%$, respectively. Both methods achieve a $100\%$ success rate for all the experiment of the $\D_{\max}\geq0.035$.
Figure~\ref{Success_rate_100steps}(b) shows the average perturbation magnitude for the successful experiments. 
More precisely, $\D_{\max}$ represents the maximum perturbation allowed, 
while the average of $\D_{t}$ represents the actual perturbation used during the control period for the successful experiments.
EOPC requires an average perturbation of approximately $0.007$--$0.011$, whereas ZOPC requires approximately $0.016$--$0.022$. 
Overall, EOPC requires less average perturbation than ZOPC.
\begin{figure}[htbp]
    \centering
    \begin{overpic}[width=1.0\textwidth,height=0.35\textheight]
    {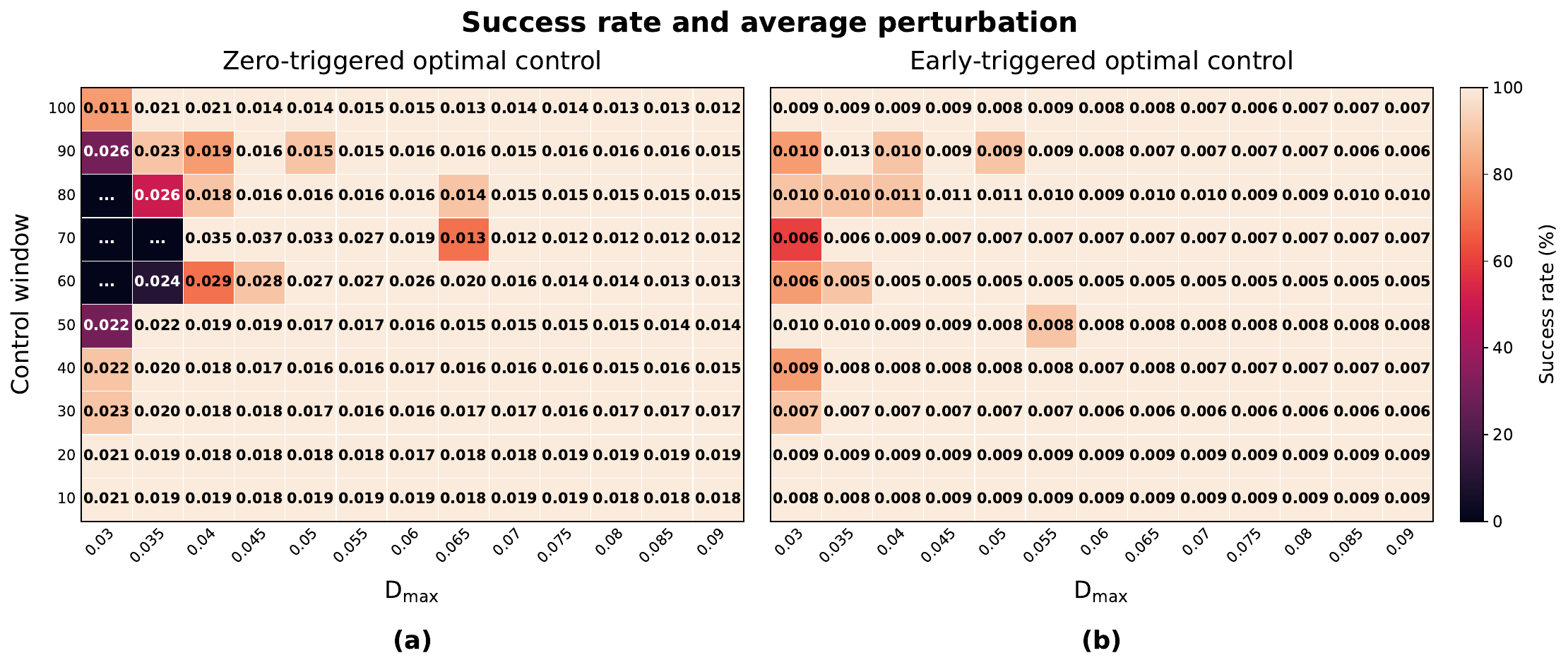}
    \end{overpic}
    \vspace{-1.1cm}
    \caption{Success rates and average perturbation magnitudes for different control-window lengths $\T$ 
    and values of $\D_{\max}$ using (a) ZOPC and (b) EOPC.}
    \label{success_and_peak_oneplot}
\end{figure}
Figure~\ref{success_and_peak_oneplot} compares the control performance of the ZOPC and EOPC for different control-window lengths $\T$
and perturbation limits $\D_{\max}$. Each combination is tested using 10 experiments.  
The color of each cell represents the success rate. 
The value inside each cell gives the average value of $\D_{t}$ of the successful experiments. 
The symbol ``$\cdots$'' indicates that the success rate is zero.

For ZOPC, the control windows of $\T=10$ and $20$ time steps give a success rate of $100\%$ for all tested values of $\D_{\max}$. 
When $\D_{\max}=0.030$, the average perturbation is $0.021$ for both $\T=10$ and $20$, respectively. 
However, longer control windows do not always give the same result. 
For example, a control window of $\T=80$ time steps gives a success rate of $0\%$ for the same perturbation limit. 
This indicates that the method works more reliably with shorter control windows, particularly for smaller perturbation limits. 
The lowest average perturbation with a $100\%$ success rate is approximately $0.012$. 
This occurs for the smallest control window $\T=70$ time steps and the smallest $\D_{\max}=0.07$.

On the other hand, EOPC also performs better for smaller perturbation limits with short control windows. 
Control windows of $\T=10$ and $20$ time steps achieve a $100\%$ success rate for all tested perturbation limits. 
For $\D_{\max}=0.030$, the average perturbations are approximately $0.008$ and $0.009$ for $\T=10$ and $\T=20$, respectively. 
Other window lengths give lower success rates for various perturbation limits. 
All window lengths achieve a $100\%$ success rate when $\D_{\max}\geq0.060$. 
The smallest average perturbation among combinations with a $100\%$ success rate is approximately $0.005$, 
obtained for $\T=60$ time steps with $\D_{\max}=0.054$. 
For this window, increasing $\D_{\max}$ further keeps the average perturbation close to $0.005$. 
In contrast, for $\D_{\max}=0.050$, a window of $\T=80$ time steps requires an average perturbation of approximately $0.011$, 
despite achieving the same success rate. 
Therefore, a longer control window does not necessarily reduce the required perturbation.

\subsection{Comparison with existing control methods}\label{Comparison}

In this section, we compare our proposed control methods with existing methods reported in the literature. 
For comparison, we consider the maximum perturbation magnitude $\D_{\max}$, the prediction horizon $\T$, 
and the control success rate. 

In \cite{Kawasaki2024}, Kawasaki and Kotsuki also applied OPC theory but with a different control methodology. 
They used the ensemble Kalman filter for state estimation before forecasting, whereas our methods use the known system state. 
In their method, the Nature Run (NR) is firstly generated using the Lorenz--63 model. 
Gaussian noise is then added to the NR to generate noisy observations. 
These observations are used to estimate the system state, and the estimated state is then used to forecast the future trajectory. 
If at least one forecast ensemble member predicts a regime shift, they compute a control input and apply it to the NR. 
They tested different forecast horizons of $10, 20, 40,$ and $50$ steps, and concluded that $20$ steps forecast provides the best performance. 
In this experiment, they obtained a success rate of $0.932$ with an ensemble size of $50$ and the perturbation constraint $|\u| \leq 20$. 
The corresponding mean total control input is $111.2$, which is the sum of the Euclidean norms of the control inputs 
over the period of $2000$ time steps averaged over $1000$ experiments. 
As a result, the average Euclidean norm of the control inputs is about $5.56$.

For comparison and as reported in Figure~\ref{success_and_peak_oneplot}, both ZOPC and EOPC achieve a success rate of $100\%$ 
for forecast horizons of $10$ and $20$ steps. 
The maximum control magnitudes are $|\u|=3, \;\!3.5,\;\! 4, \ldots,\;\! 9$. 
In the special case of a maximum control magnitude of $3$, our average Euclidean norm $|\u|$ of the perturbations is $2.1$
by the ZOPC for both forecast horizons. 
For EOPC, the corresponding values are $0.8$ and $0.9$, respectively. 
However, their forecasts are based on noisy observations, whereas ours are based on the known system state. 
Therefore, a direct comparison of success rates and perturbation magnitudes is difficult.

Before comparing our results with those of other methods, we want to mention some differences in the control frameworks. 
In the CSE and MPC methodologies, noisy observations are used to forecast the future trajectory of the system state. 
Based on these forecasts, the control or perturbation is calculated and then applied to the NR. 
In contrast, our method uses the Lorenz--63 model to forecast the trajectory directly from the known system state, 
without additional perturbation and the data assimilation step. 
Therefore, the control frameworks and experimental settings are different, making a fair direct comparison difficult. 
Nevertheless, we compare the reported success rates and perturbation magnitudes for reference.

\begin{figure}[httb]
    \centering
    \begin{overpic}[width=0.9\textwidth,height=0.3\textheight]
    {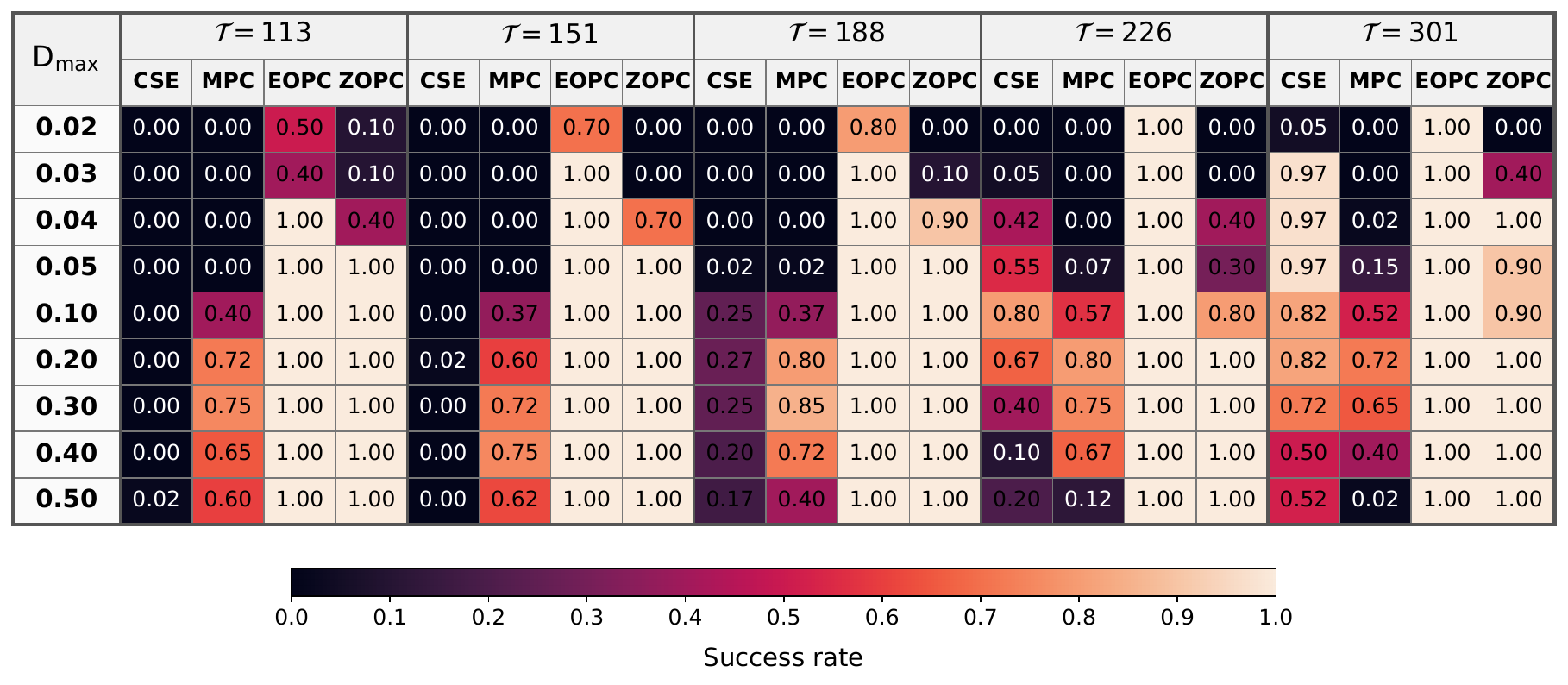}
    \end{overpic}
    \caption{Control success rates of CSE, MPC, EOPC and ZOPC for different $\D_{\max}$ and $\T$.}
    \label{control_success_rate_comparison}
\end{figure}
In \cite{Nagai2025}, they compared the MPC results with those of CSE. Figure~\ref{control_success_rate_comparison} compares the MPC and CSE results with those obtained using our EOPC and ZOPC methods. For small perturbation limits, EOPC generally performs better than the other methods across the prediction horizons tested. 
For example, when $\D_{\max}=0.02$ and $\T=113$, EOPC achieves a success rate of $0.50$, while ZOPC achieves $0.10$, 
and both CSE and MPC have a success rate of $0.00$. 
Similarly, for $\D_{\max}=0.05$ and $\T=113$, both EOPC and ZOPC achieve a success rate of $1.00$, 
while CSE and MPC remain unsuccessful. 
For $\D_{\max}=0.10$ and $\T=113$, both EOPC and ZOPC achieve success rates of $1.00$, compared with $0.40$ for MPC and $0.00$ for CSE.
Moreover, EOPC achieves a success rate of $1.00$ for all prediction horizons when $\D_{\max}\geq 0.04$.

CSE performs better than MPC and ZOPC for some small perturbation limits when the prediction horizon is long. 
For example, when $\D_{\max}=0.03$ and $\T=301$, CSE achieves a success rate of $0.97$, 
while ZOPC achieves $0.40$ and MPC achieves $0.00$. 
However, EOPC achieves a success rate of $1.00$ under the same conditions. 
For larger perturbation limits, both EOPC and ZOPC show consistently high success rates. 
When $\D_{\max}\geq 0.20$, both methods achieve a success rate of $1.00$ for all prediction horizons tested. 
In contrast, MPC and CSE generally show lower success rates, although MPC outperforms CSE in several cases.

Therefore, EOPC is the most reliable method across the tested perturbation limits and prediction horizons, 
particularly for small perturbation limits. 
ZOPC also becomes highly effective when the perturbation limit is sufficiently large, 
while CSE performs well in some cases with longer prediction horizons. 
MPC achieves moderate success rates for intermediate perturbation limits but does not outperform EOPC in any tested case.

\section{Conclusion}\label{conclusion}

In this study, we develop the OPC theory to investigate small perturbations that can guide chaotic trajectories 
and maintain them within a desired region. 
Firstly, we consider an OPC formulation in which the controlled trajectory follows a predefined reference or target trajectory. 
The control aims to make the natural system trajectory follow the reference trajectory 
while keeping the required control perturbation as small as possible. 
In this formulation, the reference trajectory plays a role similar to that of observational data in data assimilation. 
The OPC method determines the perturbation that reduces the difference between the system state 
and the target trajectory while satisfying the given constraints. 

Secondly, we consider EOPC and ZOPC with state and control constraints. 
Both methods forecast the system state to identify possible future constraint violations. 
If the forecast predicts a constraint violation, the method activates control before the predicted violation. 
The control window length defines the control activation time as the number of time steps before the predicted violation step. 
The method then applies the optimal perturbation from the activation time to the predicted violation time. 
The state constraints define the desired region, and the optimal perturbation guides the system into this region. 
Both methods successfully shift uncontrolled trajectories into the desired region. 
The results show that their performance depends on the maximum allowed perturbation magnitude $\D_{\max}$ 
and on the control-window length $\T$. 
EOPC activates control before the forecast trajectory reaches the zero boundary. 
In contrast, ZOPC sets the boundary at zero and activates control when the forecast predicts a violation. 
Therefore, EOPC generally achieves higher success rates when the available perturbation is limited. 
As $\D_{\max}$ increases, both methods achieve higher success rates and become more effective at keeping the system 
within the desired region.

Finally, in the framework of Lorenz--63 system we compare the proposed methods with CSE and MPC to highlight their advantages. 
For $\T=113$ and $\D_{\max}=0.02$, EOPC achieves a success rate of $50\%$, compared with $10\%$ for ZOPC and $0\%$ for both CSE and MPC. 
When $\D_{\max}\geq0.20$, both EOPC and ZOPC achieve a $100\%$ success rate for all tested control-window lengths. 
However, CSE performs well for some longer control windows, achieving a success rate of $97\%$ for $\D_{\max}=0.03$ and $\T=301$, 
compared with $40\%$ for ZOPC. 
Therefore, EOPC provides a clear advantage for small perturbation limits and maintains a high success rate 
across different control-window lengths, while ZOPC becomes highly effective when larger perturbations are allowed. 
Although CSE and MPC perform well under certain conditions, EOPC consistently achieves the highest 
or equal success rate among the tested methods. 
These results demonstrate that the proposed state-constrained optimal control methods provide an effective approach 
for controlling chaotic systems.

Future work can extend this approach to higher-dimensional models and evaluate it under observation errors, 
model uncertainty, and more realistic weather-prediction models. 
The main challenge in high-dimensional settings is the computational cost. 
We can also investigate how machine learning and data assimilation can be combined to improve computational efficiency. 
For example, machine learning can provide a good initial guess, reducing the number of iterations needed for a faster convergence
of the FBDEs.

\section*{\textbf{CRediT authorship contribution statement}}

\textbf{I. Haq}: Writing – original draft, Software, Methodology, Conceptualization; \textbf{S. Richard}: Writing – editing, Methodology, Conceptualization, Formal analysis 

\section*{\textbf{Competing interests}}
We declare that we have no competing interests.

\section*{\textbf{Data availability}}

All data used in this study are available in the GitHub repository at (link to be added).

\section*{\textbf{Code availability}}
The code supporting the findings of this study will be made publicly available upon acceptance of the manuscript, and a link to the GitHub repository will be provided here.

\section*{\textbf{Funding}}

This research received no specific grant from any funding agency in the public, commercial, or not-for-profit sectors.

\end{document}